%% file: main.tex
\documentclass[11pt]{amsart}
\usepackage[T1]{fontenc}
\usepackage{lmodern}
\usepackage[margin=1.15in]{geometry}
\usepackage{microtype}
\usepackage{amsmath,amsthm,amssymb,mathtools,booktabs,enumitem}
\usepackage{xcolor}
\definecolor{ink}{gray}{0}
\definecolor{marine}{gray}{0.15}
\definecolor{copper}{gray}{0.35}
\usepackage{array}
\usepackage{tikz}
\usetikzlibrary{arrows.meta,calc,positioning}
\usepackage{listings}
\usepackage{cite}
\usepackage[hidelinks]{hyperref}

\newtheorem{theorem}{Theorem}[section]
\newtheorem{lemma}[theorem]{Lemma}
\newtheorem{proposition}[theorem]{Proposition}
\newtheorem{corollary}[theorem]{Corollary}
\theoremstyle{definition}
\newtheorem{definition}[theorem]{Definition}
\newtheorem{axiom}[theorem]{Axiom}
\theoremstyle{remark}
\newtheorem{remark}[theorem]{Remark}

\newcommand{\blank}{\square}
\newcommand{\nn}{\mathbb N}
\newcommand{\kind}[1]{\textsc{#1}}
\newcommand{\fhead}[1]{\par\smallskip\noindent\textbf{#1}\enspace}
\newcommand{\B}{\mathsf{B}}
\newcommand{\Rd}{\mathsf{R}}
\newcommand{\J}{\mathsf{J}}
\newcommand{\Ctl}{\mathsf{C}}
\newcommand{\G}{\mathsf{G}}
\newcommand{\cell}[1]{\mathsf{#1}}
\newcommand{\prof}{\operatorname{prof}}
\newcommand{\site}{\operatorname{site}}

\newcommand{\qu}{\operatorname{question}}
\newcommand{\dcl}{\operatorname{dcl}}
\setlist{leftmargin=1.85em,itemsep=3pt,topsep=5pt}
\begin{document}

\title[A finitely axiomatizable theory with three countable models]%
{A finitely axiomatizable complete theory\\
with exactly three countable models}

\author{Dean Menezes}
\address{University of Texas at Austin}
\email{dean.menezes@utexas.edu}


\begin{abstract}
We construct a sentence of a finite relational language whose
theory is complete, has only infinite models, and has exactly
three countable models up to isomorphism. This answers a question
of Peretyat'kin. A dense linear order carries an increasing
sequence whose terms are recovered one by one by finite clique
tests. A finite system of local rules on triangles forces
extensions over arbitrarily large finite sets. The countable
models are then classified by the cut above the sequence.
Every homomorphism between models of the sentence is an elementary
embedding, so its theory is model complete. A variant gives, for
every \(n\ge3\), a finitely axiomatizable complete theory with
exactly \(n\) countable models.
\end{abstract}

\maketitle

\section{Introduction}\label{sec:intro}

Let \(T\) be a complete theory in a countable language with
infinite models. Vaught proved that \(T\) cannot have exactly two
countable models up to isomorphism~\cite[Theorem~6.1]{V}. In the
same paper he recorded Ehrenfeucht's example of a theory with
exactly three~\cite[pp.~318--319]{V}: a dense linear order without
endpoints together with an increasing sequence of named points
\(c_0<c_1<\cdots\), whose three countable models are distinguished
by the cut above the sequence. Complete theories with finitely
many, but more than one, countable models are now called
\emph{Ehrenfeucht theories}. Peretyat'kin gave a second example,
built on a dense meet-tree~\cite{Per73}, and Lachlan proved that
no superstable theory is an Ehrenfeucht theory~\cite{Lac73}. Many
further structural results are known~\cite{Woo78,Pil78,Pil80a,
Pil80b,ITP98,Tan06,Tan07b}. For the present state of the subject
we refer to the survey of Pillay and
Tanovi\'c~\cite[Section~3]{PT}.

Most known examples are obtained from an \(\omega\)-categorical
theory with the strict order property by adding infinitely many
constants or unary predicates~\cite[Section~3.1]{PT}, and so have
infinite languages. Vaught's finite-language variant, discussed
below, still needs infinitely many axioms. Peretyat'kin
asked~\cite[p.~347, question~2]{P80} whether there is a complete
finitely axiomatizable theory with exactly \(n\) countable models,
where \(3\le n<\omega\). The question reappears in his
monograph~\cite[Appendix, Question~6]{P97},\footnote{There the
range is printed as \(1<n<\omega\); the case \(n=2\) is excluded
by Vaught's theorem.} and for \(n=3\) it was asked again
in~\cite{MSE}. We answer it affirmatively.

\begin{theorem}\label{thm:main}
There is a sentence \(\Phi\) of a finite relational language
whose singleton theory is consistent and complete, has no finite
models, and has exactly three countably infinite models up to
isomorphism.
\end{theorem}

\begin{theorem}\label{thm:core}
Every homomorphism between models of the sentence \(\Phi\)
constructed in Section~\ref{sec:sentence} is an elementary embedding. In particular
the theory of \(\Phi\) is model complete.
\end{theorem}

In Section~\ref{sec:spectrum} we vary the construction to obtain
every finite count: for every \(n\ge3\) there is a sentence of a
finite relational language whose theory is complete, has only
infinite models and has exactly \(n\) countable models, and again
every homomorphism between models can be required to be elementary
(Corollary~\ref{cor:many}). Together with Vaught's theorem, this
shows that the possible finite numbers of countable models of
finitely axiomatizable complete theories with infinite models are
exactly \(1,3,4,5,\ldots\) (Remark~\ref{rem:spectrum}).

The theory of \(\Phi\) fits what is known about Ehrenfeucht
theories. Its level order is a dense linear order definable without
parameters, so the theory has the strict order property, and each
term \(c_i\) of the sequence is definable without parameters, so
\(\dcl(\emptyset)\) is infinite. Tanovi\'c proved that every
Ehrenfeucht theory with infinite \(\dcl(\emptyset)\) has the
strict order property~\cite{Tan06}, a case of the conjecture,
still open in general, that every Ehrenfeucht theory has
it~\cite[Conjecture~1]{PT}. Naming the \(c_i\) by constants is a
definitional expansion with the same countable models, and our
theory interprets a variant of Ehrenfeucht's example, namely the
level order with its definable sequence; this is in line
with~\cite{Tan07b}. What is new is that the sequence is forced by
a single axiom in a finite language.

\subsection*{The difficulty}

Vaught also gave a version of Ehrenfeucht's example with finitely
many symbols~\cite[pp.~319--320]{V}. In that version the points
are equivalence classes of prescribed finite sizes. For every
positive integer \(m\) there is exactly one class of size \(m\).
This example illustrates the difficulty of obtaining a finite
axiomatization. Given a proposed axiom of quantifier rank \(q\),
enlarge just one class of size \(m>q\) to countably infinite,
preserving the quotient order. In \(q\) moves one can match
elements identically outside that class and maintain a partial
bijection inside it. Thus the axiom cannot distinguish the change,
although the size-\(m\) requirement fails. Our construction uses
further relations to force the finite sizes, now measured by
cliques.

\subsection*{The three possibilities}

Consider a countable dense linear order \(P\) with least point
\(c_0\), no last point, and a distinguished sequence
\[
                      c_0<c_1<c_2<\cdots .
\]
Write \(U=\{p\in P\mid c_i<p\text{ for all }i\}\).
Here \(U\) is external notation. We temporarily name
each \(c_i\) separately. A predicate for their range would let one
express cofinality in a single sentence.

There are exactly three possibilities for the marked order up
to isomorphism. The set \(U\) can be empty, have a least point,
or be nonempty with no least point. Indeed, the order between
successive terms is countable, dense and without endpoints, and so
is a nonempty \(U\) once its least point, if any, is removed. The
orders agree on every
sentence with finitely many of the points named, since any two
matching finite initial segments extend to an order isomorphism.

How can we keep this count in a finite language with one axiom?
We construct additional sorts with two properties.
\begin{enumerate}
\item The \(i\)-th point is the unique level whose associated
graph has maximum clique size \(i+2\). Thus each \(c_i\) has its
own definition without parameters.
\item Given the whole sequence, the additional sorts are unique
up to isomorphism in a countable model. Given just a game length,
one can still match all the data used during the game by aligning
a long enough finite initial segment of the sequence.
\end{enumerate}
The second property will imply that a single sentence cannot
detect whether the sequence is cofinal, even when the formula
quantifies over the extra sorts.

For example, the formula defining \(c_5\) asks for a clique of
size seven and excludes one of size eight in the graph at that
level. Its analogue for \(c_i\) grows with \(i\). The finite
language names only the least point. We recover the rest using
the same finite set of rules at all levels.

\input{plan}
\input{ground}
\input{network}
\input{forcing}
\input{existence}
\input{sentence}
\input{classification}
\input{maps}
\input{spectrum}

\appendix
\input{axioms}
\input{signature}

\input{references}

\end{document}

%% file: plan.tex
\subsection*{How the finite axiom works}

We first describe rules for finite lists of arbitrary length. We
then construct an auxiliary network that forces these rules by
checking requests for entries at up to two old nodes.
The entries themselves can contain further parameters.

The first four sorts, collectively the \emph{ground}, consist of
\(P\), a family of coloured linear orders over \(P\), tickets,
and rows. A ticket names a vertex of a coloured order. A row can
answer several tickets at once, giving a vertex for each. Pairwise
constraints on the answers can force a clique in one fibre in
response to data in another. Requiring suitable answers for every
finite list of tickets will force both the existence and the
uniqueness of the next distinguished level.

There is one more sort, consisting of the nodes of the network.
Nodes have three roles. One role asks for an answer, another lets
individual input constraints reach that answer, and the third
specifies which problem to solve. A rule on triangles checks
one constraint at a time. Crucially, the network can also ask for
a new \emph{network node}. To see why this helps, suppose a compatible request
specifies the entries of a new node at five old nodes. Solve
three smaller requests, each leaving out a different old node.
The three solutions have the same profile. Each dot stands for a
guaranteed entry, including a blank if that was requested.
\begin{center}
\begingroup\renewcommand{\arraystretch}{1.08}
\begin{tabular}{@{}lccccc@{}}
\toprule
 & \(x_1\)&\(x_2\)&\(x_3\)&\(x_4\)&\(x_5\)\\
\midrule
First solution & &\(\bullet\)&\(\bullet\)&\(\bullet\)&\(\bullet\)\\
Second solution &\(\bullet\)&&\(\bullet\)&\(\bullet\)&\(\bullet\)\\
Third solution &\(\bullet\)&\(\bullet\)&&\(\bullet\)&\(\bullet\)\\
\bottomrule
\end{tabular}
\endgroup
\end{center}
The omitted entries are unknown. Each column still has at least two
votes for the prescribed entry.
We arrange that a new node can copy all such majorities. The same
calculation applies to any request of size at least three. Why can
we safely require such a copy? Each triangle involving the
new node uses only two of its entries. Two subsets of size two
in a set of three intersect, so one of the old nodes witnesses the
compatibility of both majority entries. We will take special care
of entries for which there is no majority.

\begin{figure}[ht]
\centering
\begin{tikzpicture}[x=1cm,y=1cm,
  box/.style={draw,rounded corners=2pt,align=center,font=\footnotesize,
              text width=3.2cm,inner sep=3pt,minimum height=0.95cm},
  arr/.style={-{Stealth[length=1.8mm]},thick},
  head/.style={font=\footnotesize\itshape}]
 \node[head] at (0,1.1) {In every model};
 \node[head] at (4.2,1.1) {Construction};
 \node[head] at (8.4,1.1) {Comparison};
 \node[box] (marks) at (0,0) {Lemmas~\ref{lem:marks}, \ref{lem:retain},
   \ref{lem:copy}\\ marking and copying};
 \node[box] (lists) at (0,-1.6) {Corollary~\ref{cor:lists}\\ the ground is full};
 \node[box] (names) at (0,-3.2) {Proposition~\ref{prop:names},
   Lemma~\ref{lem:groundfull}\\ names and ground extensions};
 \node[box] (large) at (0,-4.8) {Proposition~\ref{prop:large}\\ all finite requests};
 \node[box] (gage) at (4.2,0) {Lemma~\ref{lem:groundage}\\ finite ground diagrams};
 \node[box] (gex) at (4.2,-1.6) {Lemma~\ref{lem:groundexist}\\ a full ground};
 \node[box] (board) at (4.2,-3.2) {Lemmas~\ref{lem:board},
   \ref{lem:prescription}\\ finite boards};
 \node[box] (real) at (4.2,-4.8) {Proposition~\ref{prop:realize}\\ every sequence occurs};
 \node[box] (clos) at (8.4,0) {Lemma~\ref{lem:closure}\\ bounded closure};
 \node[box] (ext) at (8.4,-1.6) {Lemma~\ref{lem:extend}\\ extending a match};
 \node[box] (main) at (8.4,-3.2) {Theorem~\ref{thm:main}};
 \node[box] (faith) at (4.2,-6.4) {Lemma~\ref{lem:faithful}\\ homomorphisms are faithful};
 \node[box] (core) at (8.4,-4.8) {Theorem~\ref{thm:core}};
 \node[box] (many) at (8.4,-6.4) {Corollary~\ref{cor:many}\\ every \(n\ge3\)};
 \draw[arr] (marks)--(lists);
 \draw[arr] (lists)--(names);
 \draw[arr] (marks.west) to[bend right=40] (large.west);
 \draw[arr] (gage)--(gex);
 \draw[arr] (gex.east) to[bend left=35] (real.east);
 \draw[arr] (board)--(real);
 \coordinate (bus) at (2.15,-2.42);
 \draw[thick] (names.east) -| (bus);
 \draw[thick] (large.east) -| (bus);
 \draw[arr] (bus) -- (6.55,-2.42) -- (ext.south west);
 \draw[arr] (ext)--(main);
 \draw[arr] (real.north east)--(main.south west);
 \draw[arr] (names.south east)--(faith.north west);
 \draw[arr] (faith)--(core);
 \draw[arr] (main)--(core);
 \draw[arr] (faith)--(many);
 \draw[arr] (core)--(many);
 \draw[arr] (names.north east)--(gex.south west);
 \draw[thick] (clos.east) -- (10.45,0) -- (10.45,-4.8);
 \draw[arr] (10.45,-3.2) -- (main.east);
 \draw[arr] (10.45,-4.8) -- (core.east);
\end{tikzpicture}
\caption{How the main results depend on one another.}
\label{fig:deps}
\end{figure}
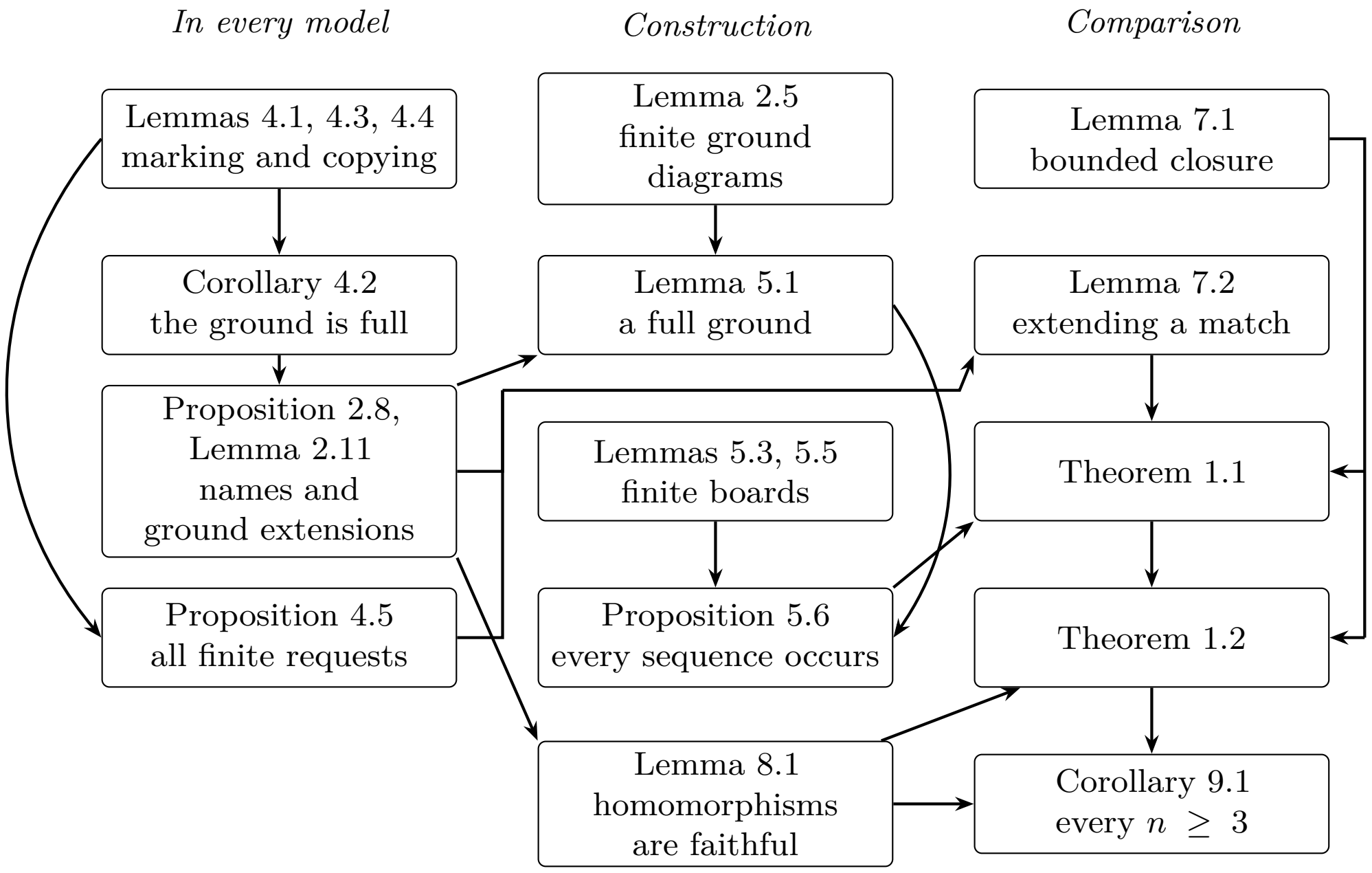

Section~\ref{sec:ground} explains how to serve the finite lists
and what follows if all such requests can be met.
Section~\ref{sec:positions} gives the local network axioms.
Section~\ref{sec:forcing} derives the list properties and
arbitrary finite network extensions in every model.
In the other direction, Section~\ref{sec:existence} constructs
a ground for each sequence, then builds a network over it by
induction on the available order labels.
Sections~\ref{sec:sentence} and~\ref{sec:classification} encode
and compare the models. Section~\ref{sec:maps} analyses
homomorphisms, and Section~\ref{sec:spectrum} obtains every
finite count \(n\ge3\). Table~\ref{tab:notation} collects the
notation, and Figure~\ref{fig:deps} shows how the
main results depend on one another.

\subsection*{Conventions}

We work with ordinary first-order structures with nonempty domain
and equality. A sort is a unary predicate, and the sorts partition
the domain. A record has a fixed finite list of possible formats,
each having finitely many fields. Its fields are elements of
specified sorts or choices from fixed finite sets. Records add
no elements to the domain. A table has exactly the stated domain,
with a unique entry on each argument. We give the one-sorted
relational translation in Section~\ref{sec:sentence}.

For the finite constructions, keep the entire order \(P\) in the
background. A finite diagram displays finitely many elements of
the other sorts and all induced data, including negative bits and
blank entries. A diagram is \emph{closed} when it contains every
non-order element occurring in a table value on displayed arguments,
including in any nested record. In taking closure we repeatedly add these elements, never inverse
images or existential witnesses. A \emph{legal} diagram obeys the
local constraints stated for its tables. Supply and density are
requirements on full models. Extension of a closed diagram preserves
every displayed entry and fixes \(P\) unless an order map is specified.

\begin{table}[ht]
\centering
\small
\renewcommand{\arraystretch}{1.12}
\begin{tabular}{@{}lll@{}}
\toprule
Symbol & Meaning & Introduced\\
\midrule
\(P,\ <,\ c_0\) & levels, their dense order, the least level
  & Def.~\ref{def:ground}\\
\(X,\ X_s\) & vertices, the fibre over the level \(s\)
  & Def.~\ref{def:ground}\\
\(H_s,\ W_s\) & colouring of pairs in \(X_s\), its graph of colour \(c_0\)
  & Def.~\ref{def:ground}\\
\((s,r,e),\ Y\) & an instance, the \(W_r\)-neighbours of \(e\)
  & Def.~\ref{def:ground}\\
\(K,\ R\) & tickets, rows & Def.~\ref{def:ground}\\
\kind{low}, \kind{up}, \kind{grow} & the three kinds of ticket
  & Def.~\ref{def:ground}\\
\(\Lambda,\ L(w,k)\) & link graph on tickets, record at a row and a ticket
  & Def.~\ref{def:ground}\\
shape & all projections of a ticket or a row
  & \S\ref{ssec:programs}\\
\(c_i,\ n_i,\ h_i\) & named levels, clique bounds \(i+2\), hits \(c_{i+1}\)
  & Def.~\ref{def:avoid}\\
\(j,\ F,\ S\) & a job, its fixed test and its test against one input
  & Def.~\ref{def:job}\\
\(Z\) & network nodes & Def.~\ref{def:nodes}\\
\(\B,\Rd,\J,\Ctl,\G\) & node profiles: state, reader, three selectors
  & Def.~\ref{def:nodes}\\
\(M(x,y)\) & entry of the pair table & Def.~\ref{def:pairs}\\
\bottomrule
\end{tabular}
\caption{Notation. Sans-serif letters denote node profiles and
entries. The italic capitals \(P,X,K,R,Z\) denote sorts.}
\label{tab:notation}
\end{table}

%% file: ground.tex
\section{The ground}\label{sec:ground}

\subsection{Finite structural axioms}

\begin{definition}[Ground axioms]\label{def:ground}
Let \(P\) be a dense linear order with least point \(c_0\) and
no last point. We use the letter \(c_0\) as notation for the least point.
Let \(X\) be the sort of vertices and \(K,R\) the sorts of tickets and
rows. A level map sends \(X\) onto \(P\). Each fibre \(X_s\) is a
dense linear order without endpoints, with a colour \(H_s(x,y)\)
in \(P\) on every unordered pair of distinct vertices in it.
Order comparisons are false between different fibres. Store the
colour in a total symmetric table on \(X^2\), with value \(c_0\) on
loops and between fibres. We use \(H_s(x,y)\) only on distinct
vertices of the same fibre \(X_s\). Write \(W_s\) for the graph on \(X_s\) given by colour
\(c_0\). All graphs are simple. Every colour equality in a test
requires the pair to be defined. Require an edge in \(W_{c_0}\)
and forbid triangles there.

An \emph{instance} is a tuple
\[
                  s<r\ \text{in }P,\qquad e\in X_r .
\]
Write \(Y\) for the set of neighbours of \(e\) in \(W_r\).
A ticket projects to an instance, one of the three kinds below,
and a vertex \(x\) in the indicated domain. A row projects to
an instance and a proposal \(q\in P\) with \(q\ge s\).
The case \(q=s\) allows abstention. Require a ticket of every
permitted projection and a row of every permitted projection,
including every choice of \(q\). There is no distinguished choice
function. There is an arbitrary simple graph \(\Lambda\), the \emph{link graph}, on
the tickets, including across instances.

At a row \(w\) and a ticket \(k\) of the same instance the record
\(L(w,k)\) is either zero or a vertex called a \emph{payment}.
In the latter case the ticket is \emph{marked} at the row.
For tickets at another instance the record is always zero.
The payment type and the test for pairs are given by the table below.
\[
\begin{array}{cccl}
\toprule
\text{kind}&\text{domain of } x&\text{payment in}&
                       \text{condition on }x\ne x'\\
\midrule
\kind{low} & X_s & X_s & q=s\ \text{or}\ H_s(x,x')\ne q\\
\kind{up} & Y   & X_s & q=r\ \text{and}\ W_r(x,x')\\
\kind{grow} & X_s & Y   & q>s\ \text{and}\ (q>r\ \text{or}\ W_s(x,x'))\\
\bottomrule
\end{array}
\]
For two marked tickets at the row, if they have the same kind,
are joined by \(\Lambda\), have distinct projected vertices, and satisfy
the condition in the last column, require their payments to be
adjacent in the \(W\)-graph of the payment fibre. Membership of a
\kind{grow} payment in \(Y\) is required even for a single ticket.
These are all the structural axioms on the ground. We call the
condition on pairs of marked tickets the \emph{payment rule}.
\end{definition}

Here is why we use these three kinds. Suppose the maximum size of
a clique in \(W_s\) is \(n\). Every clique of required payment edges
in \(X_s\) has at most \(n\) tickets since adjacent payments must
be distinct. We will use \kind{low} to force a proposal \(h\)
occurring as a colour in every \((n+1)\)-set. With that proposal
and \(r=h\), \kind{up} sends a clique in \(Y\) down to \(X_s\),
giving an upper bound \(n+1\) at \(r\). In the other direction
\kind{grow} sends an \(n\)-clique up to \(Y\), where \(e\) supplies
one more vertex. In the gap \(s<r<h\), \kind{grow} even sends
arbitrary finite sets up as cliques.

\subsection{Three finite-list rules}\label{ssec:programs}

\begin{definition}[Programs and the list property]\label{def:program}
A \emph{program} has a fixed format of parameters. It specifies a
test on the output and a test of that output against one input.
Its \emph{list property} says that for all permitted parameters and
every finite list of inputs, one output passes the fixed test and
all the individual tests. The empty list is included. An input
outside the indicated format or scope imposes nothing. Inputs
may be repeated.
\end{definition}

The list property is not an axiom. It is an intermediate
assertion, and Section~\ref{sec:positions} gives finite axioms
implying it, using the tests alone.

\fhead{The main program.}
Fix an instance, vertices \(a,b,y\in X_s\), a colour \(v\in P\),
and a bounded open interval \((x^-,x^+)\) with \(x^-<x^+\) in \(X_s\).
No distinctness of \(a,b,y\) is required. Output a row \(w\) of the
instance and \(z\in(x^-,x^+)\) with \(H_s(z,y)=v\). The proposal \(q\)
is the one on \(w\). For each finite list, \(w\) must mark
all ticket inputs of this instance on that list. The row may
depend on the list. We use tickets to force its proposal, which
controls the colours that \(z\) copies.

A vertex input \(x\in X_s\) different from
\(y\), with \(\gamma=H_s(a,x)\) defined, requires \(H_s(z,x)=\gamma\)
if any one of the following conditions holds.
\begin{align}
 & q>s\quad\text{and}\quad v=q , \label{copy:hit}\\
 & q>s\ \land\ H_s(b,y)=v\ \land\
            \big(H_s(x,y)=q\ \lor\ H_s(b,x)=\gamma\big), \label{copy:pair}\\
 & W_s(a,b)\quad\text{and}\quad H_s(b,x)=\gamma . \label{copy:edge}
\end{align}
No other demands are made. In particular an undefined colour
equality does not activate a condition. When \eqref{copy:edge}
holds the copy is required regardless of the proposal.

\fhead{The row and ticket programs.}
A shape consists of all the projections of an element of the
respective sort. For a proposed element of a fixed shape use the
following instructions.
\begin{itemize}
\item For a row, one can require inequality to a row, or prescribe
the exact record at a ticket of the same instance.
\item For a ticket, one can require inequality to a ticket,
prescribe a \(\Lambda\)-bit to a ticket, or prescribe the exact record
at a row of the same instance. Either bit value requires inequality
to its argument.
\end{itemize}
Records include their payment when marked. Require each instruction
to be well typed, in particular with the payment in the indicated
target. Two instructions are \emph{compatible} if they agree on
any identical slot and pass the following applicable tests in either
order.
\begin{itemize}
\item For a row, two record prescriptions at different tickets
must meet the payment rule using the actual tickets and \(\Lambda\)-bit.
\item For a ticket, test a bit to a ticket \(k\) and a record at
a row \(w\) by the payment rule when \(k\) has the same instance.
Use the proposed shape, the prescribed bit and record, and
\(L(w,k)\), treating the proposed ticket as different from \(k\).
\end{itemize}
There are no other compatibility conditions. A slot is specified
by the table and the actual other argument. For example, two
distinct tickets of one shape give two different slots at a row.

For an instruction used as an input, store just the form of the instruction
and its arguments with their sorts. A record argument is
either zero or a vertex. We check applicability to a shape,
including the instance and payment restrictions, at the time
of use. An inapplicable input imposes no demand.

For example, let \(q=s\) and let a marked \kind{low} ticket have
payment \(\pi\) at this row. A second \kind{low} ticket of the same
instance over a different vertex cannot have both a bit one to
the first ticket and the same payment \(\pi\) at the row.
That would require \(W_s(\pi,\pi)\). Bit zero permits the two
payments to coincide.

In each of the two programs fix a reference of the desired shape
and one individually legal instruction \(\iota\) for that shape. The output must have
the same shape and satisfy \(\iota\). Each input instruction which
holds at the reference and is compatible with \(\iota\) must hold at
the output. These are the three programs.

\begin{definition}[Full ground]\label{def:full}
A ground is \emph{full} if it satisfies the finite structural
axioms of Section~\ref{sec:ground}, including all the supply
requirements, and the list properties of the three programs.
\end{definition}

All data used to evaluate the tests of the three programs on
displayed arguments belong to the
closed diagram on those arguments. Every test is unchanged in
closed extensions.

\subsection{Making ground diagrams}\label{ssec:groundage}

\begin{definition}[Named levels and avoidance]\label{def:avoid}
Fix a strictly increasing sequence \(c_0<c_1<\cdots\) in \(P\)
starting at its least point. Put
\[
                    n_i=i+2,\qquad h_i=c_{i+1}.
\]
Call \(c_i\) a \emph{named level} and \(h_i\) its \emph{hit}.
At level \(c_i\) a clique \emph{avoiding} \(h_i\) is a set on
which every pair has colour different from \(h_i\). These colours
may vary from pair to pair. A ground diagram satisfies
\emph{avoidance} for the sequence if
\begin{equation}\label{avoidance}
\text{at each }c_i,\ \text{each clique avoiding }h_i
                    \text{ has size at most }n_i.
\end{equation}
\end{definition}

For this construction, fix an arbitrary such sequence. In addition
to the local ground axioms we impose avoidance on finite diagrams.
There is no restriction at other levels. At \(c_0\), avoidance
includes the ban on triangles in \(W_{c_0}\). Supply, existence of an edge,
density and absence of endpoints in the fibres are witness
requirements deferred to the full structure.
The legality of a diagram never tests whether a proposal on an
arbitrary row is the hit.

\begin{lemma}\label{lem:groundage}
Legal closed ground diagrams have bounded closure on boundedly
many generators. Over any such diagram, each finite list of ground witness
requests can be met in a legal closed finite extension. The same
holds for any one of the three programs with permitted parameters
and any finite list of inputs. Here all non-order arguments are
in the diagram.
\end{lemma}

\begin{proof}
No operation produces a ticket or a row. Their projections and
records add boundedly many vertices, then all further values are
labels.

For supply, fresh empty rows and fresh tickets with all bits and
records zero give all permitted shapes. For vertex supply insert
a fresh vertex in the required position of its fibre order. Give
it the hit of its level on every pair if the level is named, and
any colour otherwise. Then an avoiding clique at a name contains
no fresh vertex except as a singleton, so~\eqref{avoidance}
persists. A fresh pair in \(X_{c_0}\) with colour \(c_0\) between
them, and the hit \(h_0\) to every other vertex, gives the initial
edge. It creates no triangle in \(W_{c_0}\) and no avoiding clique
of size three.

For a row or ticket program, all retained instructions already
hold together at the reference. Shared slots agree by functionality. Each required pair
test holds by the payment rule at the reference, since a bit
prescription even of zero concerns a different ticket. Each is compatible with the new
instruction. Take a fresh element with just the prescribed records
and bits, putting zero elsewhere. Every payment obligation involving
the addition is one of the tested pairs. Inequalities hold by
freshness.

For the main program we may include all displayed tickets
of the instance and all vertices of \(X_s\) in the diagram
among the inputs. Give a fresh row exactly the requested marks.
Choose \(q=h_i\) if \(s=c_i\), and \(q=s\) otherwise.
First insert a fresh \(z\) in the required interval, giving it
the required colours and \(q\) on unspecified pairs in
its fibre. In the named case
suppose an avoiding clique of size \(n_i+1\) used \(z\). If it
omits \(y\), replace \(z\) by \(a\), which was distinct from
every other member and had the copied colours there. If it contains
\(y\), then \(v\ne q\). In case \(H_s(b,y)=v\), every other
old member \(x\ne y\) of this clique has \(H_s(x,y)\ne q\).
Thus each required copy at it used an agreement with \(b\),
by \eqref{copy:pair} or \eqref{copy:edge}. Replace \(z\) by \(b\).
In the remaining case every copy must use \eqref{copy:edge}.
There are \(n_i-1\ge1\) old members other than \(y\), so \(a,b\)
are \(W_s\)-adjacent. Delete \(z,y\) and adjoin
\(a,b\) to those \(n_i-1\) members. Either may equal the deleted
\(y\). In every case we have contradicted \eqref{avoidance}.
In the last two cases the agreed colours imply that neither
replacement coincides with any of the vertices to which it has a
defined colour. Also \(c_0\ne h_i\), so a \(W_s\)-edge avoids \(h_i\).

For each kind separately form the graph of required payment
edges among marked tickets. A clique projects injectively to
vertices in the source. At \(s=c_i\) the \kind{low} graph has
clique bound \(n_i\) by \eqref{avoidance}. The \kind{up} graph
can have an edge only at \(r=h_i\), where adjoining \(e\) to
a clique of neighbours gives the same bound \(n_i\) for the
graph. At unnamed \(s\) both targets are unrestricted.

For \kind{grow} only a named \(r=c_j\) requires a bound. If \(s\)
is unnamed the graph is edgeless. Otherwise \(s=c_i\) with
\(i<j\), so \(q=h_i\le r\) and a clique projects to a \(W_s\)
clique of size at most \(n_i\le n_j-1\). Thus in either case
the required graph with \(e\) adjoined universally has clique
bound \(n_j\).

Use a distinct fresh payment vertex for each distinct marked
ticket, giving colour \(c_0\)
on required edges and from all \kind{grow} payments to \(e\).
On each remaining distinct same-fibre pair involving a fresh
payment, use the hit of its level if named and any colour otherwise.
This includes pairs to \(z\) and between different kinds. Every new avoiding clique at
a name then satisfies the bound just proved, including those
using \(e\). This constructs the required finite extension.
\end{proof}

\subsection{Forcing the sequence}\label{ssec:hits}

Assume now just the structural axioms and the three list
properties in an arbitrary model. We have yet to find the
sequence in this model.

\begin{lemma}\label{lem:edit}
For any permitted row or ticket shape, every finite list of
individually legal, pairwise compatible instructions can be
realized simultaneously. In particular,
any finite list of permitted ticket projections can be lifted to
distinct tickets forming a \(\Lambda\)-clique.
\end{lemma}

\begin{proof}
Start with any element of the required shape, by supply. Apply
its program with the first instruction, then the second, and so on.
At each step use the last answer as reference and input all earlier
instructions. Each is retained by compatibility. Inequalities can
be included for freshness. For the last assertion choose the
tickets successively, prescribing bit one to every earlier ticket.
\end{proof}

\begin{lemma}\label{lem:proposal}
Suppose \(W_s\) has clique bound \(n\ge2\). There is an \(h>s\)
such that every \((n+1)\)-element subset of \(X_s\) has a pair
of colour \(h\). It is the unique colour of a monochromatic clique of size
\(n+1\) there. In applications of the main program at \(s\) one
can ensure \(q=h\) by adjoining finitely many ticket inputs.
\end{lemma}

\begin{proof}
For each \((n+1)\)-set \(V\) of vertices, let \(T(V)\) consist
of the colours greater than \(s\) occurring on pairs in \(V\).
We claim these finite sets have the finite intersection property. In fact,
fix any \(r>s\) and \(e\in X_r\). For the union of finitely
many such \(V\), lift the vertices to a \(\Lambda\)-clique of \kind{low}
tickets of this instance by Lemma~\ref{lem:edit}. Apply the main program
\emph{once} with all these inputs and any remaining parameters. If
\(q=s\) or \(q\) misses even one \(T(V)\), the payments on the
corresponding set form an \((n+1)\)-clique in \(W_s\), impossible.
Indeed, adjacency forces distinct payments on this set.
Thus some \(h\) belongs to every \(T(V)\). Indeed, otherwise
each member of one fixed finite \(T(V)\) could be excluded by
one further set.

In any infinite subset of \(X_s\) some point has infinitely many
neighbours there of colour \(h\). Otherwise choose \(n+1\)
points successively, at each step excluding only finitely many
points to avoid \(h\). Iterating inside infinite neighbourhoods
therefore gives arbitrarily large monochromes of colour \(h\).
A monochrome of size \(n+1\) in any other colour would avoid \(h\).
Finally, in any instance at this \(s\), include a clique of
\kind{low} tickets projecting to an \(h\)-monochrome of size
\(n+1\). Every proposal other than \(h\) gives the same payment
contradiction. Other inputs can only add obligations. This constrains the rows
marking that sample. Supply still gives rows of every permitted
proposal.
\end{proof}

\begin{proposition}\label{prop:names}
There are individually definable \(c_0<c_1<\cdots\) satisfying
\eqref{avoidance}. At \(c_i\) the maximum clique size of \(W_{c_i}\)
is \(n_i\). At every other level there are arbitrarily large
finite \(W\)-cliques.
\end{proposition}

\begin{proof}
The maximum at \(c_0\) is two. Suppose \(s=c_i\) has maximum
\(n=n_i\) and let \(h\) be as in Lemma~\ref{lem:proposal}.
Set \(c_{i+1}=h\), defined by the monochrome test. We have
the avoidance bound at \(s\). For \(r=h\), if an
\((n+2)\)-clique existed in \(W_r\), use one member as \(e\)
and lift the others to a \(\Lambda\)-clique of \kind{up} tickets.
Mark them using the main program with \(q=h\) forced. Their
payments contradict the bound at \(s\).

For any \(r>s\) and \(e\in X_r\), take an \(n\)-clique in \(W_s\)
and use a \(\Lambda\)-clique of \kind{grow} tickets over it with \(q=h\)
forced. The payments together with \(e\) give \(n+1\) in \(W_r\).
In particular the bound at \(h\) is sharp, completing the induction.
When \(s<r<h\), the same argument works with any finite set of
distinct points of \(X_s\), since \(q>r\). This gives unbounded
clique sizes in the gaps. Above all the names it suffices to use
growth from every \(c_i\). These cases exhaust the remaining
levels by taking the least higher index when one exists.
\end{proof}

\subsection{All legal stars}

\begin{definition}[Stars]\label{def:star}
A \emph{star} on distinct \(x_1,\ldots,x_d\) of \(X_s\) requests a
centre different from all of them, with prescribed incident
colours \(v_1,\ldots,v_d\), in a specified nonempty open interval.
At \(s=c_i\) it is \emph{legal} if among the points with \(v_j\ne h_i\)
there is no \(n_i\)-clique avoiding \(h_i\). At other levels all
stars are legal. The star \emph{occurs} if such a centre exists.
\end{definition}

Whenever we can make a star in every interval,
we can also avoid any further finite set by shrinking the interval.

\begin{lemma}\label{lem:short}
If \(W_s\) has a \((d+1)\)-clique then all \(d\)-point stars
in \(X_s\) occur.
\end{lemma}

\begin{proof}
Ignore the interval temporarily. Let \(Z\) consist of all centres
realizing some fixed finite list of demands. Suppose \(Z\)
contains a \(k\)-clique of \(W_s\), with \(k\ge2\). Add a demand
at a new argument \(y\) with colour \(v\). We claim the new
set of centres contains a \((k-1)\)-clique.

In each call below take a bounded open interval avoiding the
finitely many vertices already used. Choose a \(k\)-clique
in \(Z\) maximizing the number of its
members joined to \(y\) by colour \(v\). Count \(y\) itself
as a failure if present. If two or more fail, remove two
failures \(a,b\), including \(y\) if present. Call the remaining
set \(C\). In the main program use any instance at \(s\)
and these \(a,b,y,v\). Input the old demand points and the
members of \(C\). Both \(a,b\) agree at each of these inputs,
in particular on colour \(c_0\) at \(C\). By \eqref{copy:edge}
we obtain a fresh \(z\in Z\) joined to \(C\) in \(W_s\) and
to \(y\) by colour \(v\). Apply the program again with the same
references and inputs, now asking for colour \(c_0\) at \(z\)
in place of the demand at \(y\). This gives a fresh \(z'\in Z\)
joined in \(W_s\) to \(C\) and \(z\). The clique
\(C\cup\{z,z'\}\) loses no successes and gains \(z\),
contradicting maximality. Hence at most one member failed, giving
\(k-1\) successful centres as claimed.

For \(d\ge1\), start with the given clique and apply the claim
to the first \(d-1\) demands. A \(W_s\)-edge remains among
their centres. Use its endpoints as \(a,b\) one last time
with \eqref{copy:edge}, making the final demand in the required
interval. The empty star uses density.
\end{proof}

\begin{lemma}\label{lem:groundfull}
In a full ground, every legal star occurs.
Let \(A\) be a finite closed ground subdiagram and \(A^+\)
a finite closed ground extension of \(A\).
If \(A^+\) satisfies the local constraints and~\eqref{avoidance}
for the recovered sequence, then \(A^+\) embeds over \(A\),
fixing \(P\).
\end{lemma}

\begin{proof}
By Proposition~\ref{prop:names} and Lemma~\ref{lem:short}
only lengths \(d\ge n_i\) at \(s=c_i\) remain. Induct on length.
Force \(q=h_i\) in the main program using Lemma~\ref{lem:proposal}.
If a demanded colour is \(h_i\), use that argument as \(y\),
\(v=h_i\), and a witness for the deletion of \(y\) as \(a=b\).
Input all the other demand points. Condition \eqref{copy:hit}
gives the star.

Otherwise two old arguments \(y,x_*\) have mutual colour \(h_i\),
by legality. Use centres for the two separate deletions as
\(a\) for deletion of \(y\) and \(b\) for deletion of \(x_*\).
Take \(v\) the demand at \(y\), so \(H_s(b,y)=v\). Input the
other demand points. Condition \eqref{copy:pair} copies the
colour from \(a\) at \(x_*\) since \(H_s(x_*,y)=q\), and at
all remaining inputs by agreement. Both deletions were legal.
This completes the induction. At every stage the interval can be
shrunk to miss a further prescribed finite set.

We now realize the finite extension \(A^+\) of \(A\). We build an
embedding \(g\) of \(A^+\) over \(A\), fixing \(P\), in three
stages, so that every table entry of \(A^+\) between elements
already placed is carried by \(g\).

\emph{Vertices.} Insert the vertices of \(A^+\setminus A\) one at a
time. For a new vertex \(x\in X_s\) consider the star on all
images of earlier vertices of \(X_s\) in \(A^+\), with the colours
that \(x\) has to them in \(A^+\), and centre in a bounded open
interval inside the order cut that \(x\) determines. Such an
interval exists by the order axioms. The star is legal. If, at
\(s=c_i\), there were an \(n_i\)-clique avoiding \(h_i\) among the
points with colour \(v_j\ne h_i\), then this clique together with
\(x\) would be an \((n_i+1)\)-clique avoiding \(h_i\) in \(A^+\),
contrary to~\eqref{avoidance}. Choose a centre and let it be
\(g(x)\). The level, fibre order and colours of \(x\) are then
carried over to all earlier vertices.

\emph{Rows.} Insert the new rows one at a time. A new row has its
instance and proposal in the placed part. Apply
Lemma~\ref{lem:edit} to its shape with the following instructions.
Require inequality to every row placed so far. At every ticket of
\(A\) of the same instance, prescribe exactly the record of \(A^+\),
including zero records. Each instruction is individually legal,
since \(A^+\) is well typed. Any two are compatible, since the
payment rule holds in \(A^+\) and all data used by the test have
been carried over by \(g\).

\emph{Tickets.} Insert the new tickets one at a time. A new ticket
has its instance, kind and vertex in the placed part. Apply
Lemma~\ref{lem:edit} to its shape with the following instructions.
At every row placed so far of the same instance, old or new,
prescribe the record of \(A^+\), including zero records. To every
ticket placed so far, of any instance, prescribe the
\(\Lambda\)-bit of \(A^+\). These bits also give inequality to all
earlier tickets. All payments are vertices that were already
placed. Again the payment rule in \(A^+\) gives individual legality
and pairwise compatibility. Here the test for a bit to \(k\) and a
record at \(w\) uses \(L(w,k)\), which is already carried by
\(g\).

Records between a row and a ticket of different instances are
zero in both structures. Every entry of \(A^+\) among the vertices,
rows and tickets has now been prescribed at the stage where its
second argument was placed. Hence \(g\) is an embedding over
\(A\), and it fixes \(P\).
\end{proof}

%% file: network.tex
\section{A finite system of local rules}\label{sec:positions}

We now remove the three list properties from the assumptions.
Keep the structural axioms of Section~\ref{sec:ground}.

\begin{definition}[Jobs]\label{def:job}
A \emph{job} \(j\) is a choice of one of the three programs and
its parameters, subject to their stated validity tests. Write
\(F(j,v)\) for the fixed test on an output \(v\) and
\(S(j,v,i)\) for the test against a single input \(i\).
The input formats are vertex, ticket, row instruction and ticket
instruction. The outputs are tagged by the program, with the
main output a row and a vertex, the others a row or a ticket.
The fixed test requires the correct output format. The single
test is vacuous on irrelevant input formats and when the
output format is wrong, in which case the fixed test fails.
\end{definition}

\subsection{Nodes and entries}

\begin{definition}[Nodes and profiles]\label{def:nodes}
Use a fifth sort \(Z\) of nodes. Each node has a \emph{profile}
with a site \(s>c_0\) in \(P\), a role, and some additional
data. Such a site will be called positive. States mark readers.
At a selector, all marked readers test the same entry of the
state. The three selectors \(\G,\Ctl,\J\) ask respectively for
a ground output, a higher state carrying specified marks and
questions, and a copy at a higher site. In the table, the letters in the tags column refer to the
actual levels in the profile. The tags control which higher nodes
we may refer to.
\begin{center}
\begin{tabular}{@{}llll@{}}
\toprule
Profile & Role & Tags in order & Additional requirements\\
\midrule
\(\B(s,b)\) & state & \(b\) & \(s<b\)\\
\(\Rd(s,u,v)\) & reader & \(u,v\) & \(s<u,\ s<v\)\\
\(\J(s,p,t)\) & selector & \(p,t\) & \(s<p<t\)\\
\(\Ctl(s,p,t,d)\) & selector & \(p,t\) &
   \(s<p<t,\ \prof(d)=\B(p,t)\)\\
\(\G(s,j)\) & selector & none & \(j\) is a valid job\\
\bottomrule
\end{tabular}
\end{center}
The two tags of a reader may coincide. A node of profile
\(\G(s,j)\) has no tags even if \(j\) uses levels.
\end{definition}

\begin{definition}[The pair table]\label{def:pairs}
The table \(M(x,y)=M(y,x)\) gives one entry for every pair of
nodes, including equal pairs. The entry is blank (\(\blank\))
unless the nodes have different roles and the same site.
At a common site \(s\) the nonblank possibilities are as follows.
A star indicates that the entry must be nonblank. Everywhere
else blank is allowed.
\begin{center}
\begin{tabular}{@{}lll@{}}
\toprule
Profiles at \(s\) & Entry & Description\\
\midrule
\(\B,\Rd\) & \(\cell{mark}\) & The state marks the reader\\
\(\Rd,\G\) & \(\cell{input}(i)\) & An input to a ground program\\
\(\Rd,\J\) & \(\cell{arg}(x)\) & A node to be tested\\
\(\Rd,\Ctl\) & \(\cell{both}(x,y)\) & Two readers to be marked\\
\(\Rd,\Ctl\) & \(\cell{keep}(a)\) & A selector whose question is to be kept\\
\(\B,\G\) \(*\) & \(\cell{answer}(j,v)\) & A ground output\\
\(\B,\Ctl\) \(*\) & \(\cell{control}(d,z)\) & A state \(z\) with the profile of \(d\)\\
\(\B,\J\) & \(\cell{copy}(\rho,z)\) & Three references and a result\\
\bottomrule
\end{tabular}
\end{center}

The following restrictions apply at a common site \(s\).
Symmetry of \(M\) leaves every field of an entry unchanged,
including the order of the two slots in \(\cell{both}(x,y)\).
\begin{itemize}
\item At \(\Rd(s,u,v),\J(s,p,t)\), the argument \(x\) has site
\(p\) and every tag of \(x\) belongs to \(\{u,v\}\).
\item At \(\Rd(s,u,v),\Ctl(s,p,t,d)\), the readers \(x,y\)
in a \(\cell{both}\) entry have site \(p\) and may coincide.
The \(a\) in a \(\cell{keep}\) entry is a \(\J\)-selector at
\(p\). All tags on these indicated nodes belong to \(\{u,v,t\}\).
\item At a state and \(\G(s,j)\), the entry repeats \(j\) and
\(F(j,v)\) holds. An \(\cell{input}\) entry between a reader
and that selector may give any input of any of the four formats.
\item At a state and \(\Ctl(s,p,t,d)\), the entry repeats \(d\)
and the result \(z\) has profile \(\B(p,t)\).
\item At \(\B(s,b),\J(s,p,t)\), a nonblank entry gives an
ordered triple \(\rho=(r_1,r_2,r_3)\) and a result \(z\).
All four nodes have the same profile at site \(p\).
The ordered list of its tags must be a prefix of \((t,b)\).
The references may repeat and the result may be a reference.
\end{itemize}
Every node mentioned in a profile or entry has strictly higher
site. Its site and tags come from the sites and tags of the
source node or pair.
\end{definition}

The last restriction on network nodes leaves
ground job parameters free. It bounds chains of references in
Section~\ref{sec:classification}. Strict ascent alone would not suffice.

\begin{definition}[Questions and winners]\label{def:winner}
Define \(\qu\) of a \(\cell{copy}(\rho,z)\) entry to be the
ordered triple \(\rho\). Its value on every other entry is blank.
An entry \(m\) \emph{wins at \(x\)} for \(\rho\) when at least
two of \(M(r_1,x),M(r_2,x),M(r_3,x)\) equal \(m\). We count indices
even if the references repeat. Blank can win, and for a nonblank
entry the comparison includes every field, including any result.
\end{definition}

\subsection{The triangle rule}

\begin{definition}[The triangle rule]\label{def:triangle}
Take a state \(w\), a reader \(\eta\), and a selector \(a\) at one
site. When \(M(w,\eta)=\cell{mark}\), the reader's entry at \(a\)
imposes a test on the state's entry there. We say that the
reader \emph{exposes} that test. The following table lists all
obligations. A missing case imposes nothing.
\begin{center}
\begingroup\renewcommand{\arraystretch}{1.18}
\begin{tabular}{@{}lll@{}}
\toprule
\(M(w,a)\) & \(M(\eta,a)\) & Required conclusion\\
\midrule
\(\cell{answer}(j,v)\)&\(\cell{input}(i)\)& \(S(j,v,i)\)\\
\(\cell{control}(d,z)\)&\(\cell{both}(x,y)\)&
  \(M(z,x)=M(z,y)=\cell{mark}\)\\
\(\cell{control}(d,z)\)&\(\cell{keep}(a')\)&
  \(\qu M(z,a')=\qu M(d,a')\)\\
\(\cell{copy}(\rho,z)\)&\(\cell{arg}(x)\)&
  \(z\ne x\) and \(M(z,x)\) equals any winner\\
\bottomrule
\end{tabular}
\endgroup
\end{center}
In the last line the winner is for \(\rho\) at \(x\).
Even if there is no winner we require \(z\ne x\).
In the third line only the question is retained. A nonblank
question determines the references, leaving the new result free
to meet new tests.

Call the state--selector entries \(\cell{answer}\), \(\cell{control}\)
and \(\cell{copy}\) \emph{applications}. The rule can be applied
to three entries alone. Whenever one is a mark, test the other
two against the table in both orders. By typing there is at most
one applicable order. Every triangle with a blank side passes, as
does every triangle with two applications. The test can inspect entries
between higher nodes named in the three given entries.
\end{definition}

\begin{center}
\begin{tikzpicture}[x=1cm,y=1cm, every node/.style={font=\small},
  dot/.style={circle,fill=marine,inner sep=2.3pt},
  arr/.style={-{Stealth[length=2.1mm]},draw=copper,thick},
  lab/.style={fill=white,inner sep=2pt}]
  \node[dot,label=left:{State \(w\)}] (w) at (0,0) {};
  \node[dot,label=above:{Reader \(\eta\)}] (u) at (2.1,1.55) {};
  \node[dot,label=right:{Selector \(a\)}] (a) at (4.2,0) {};
  \draw[thick,marine] (w) -- node[lab,sloped,above]{\(\cell{mark}\)} (u)
    -- node[lab,sloped,above]{\(\cell{arg}(x)\)} (a)
    -- node[lab,below]{\(\cell{copy}(\rho,z)\)} (w);
  \draw[arr] (5.25,0.92) -- node[lab,above]{test} (6.58,0.92);
  \node[dot,label=left:\(z\)] (z) at (7.25,0.92) {};
  \node[dot,label=right:\(x\)] (x) at (9.8,0.92) {};
  \draw[marine,thick] (z) -- node[lab,above]{\(M(z,x)\)} (x);
  \node at (8.53,0.32){\(z\ne x\)};
  \node[text=marine] at (8.53,-0.52) {higher site \(p\)};
  \node[text=marine] at (2.1,-0.85) {site \(s<p\)};
\end{tikzpicture}

\small The triangle at \(s\) imposes a test at \(p\). The line
on the right denotes a lookup, possibly blank.
\end{center}

\subsection{The small witness axiom}\label{sec:small}

\begin{definition}[Requests]\label{def:request}
A \emph{request} specifies a valid profile \(Q\) for a node, a finite set
\(D\) of nodes at the same site of roles different from the role
of \(Q\), and one entry \(m_x\) at each \(x\in D\). All parameters
in the profile and entries are from the structure. The request
\emph{passes} if every \(m_x\) has allowed type at \(Q,\prof(x)\),
including the condition on when blank is permitted, and
\[
              m_x,\ m_y,\ M(x,y)
        \quad\text{pass the triangle rule for every }x,y\in D .
\]
The role condition makes each \(x\) different from the proposed
node. All lookups for the triangle rule can be done before any
witness is chosen. A witness \(z\) has profile \(Q\) and satisfies
\(M(z,x)=m_x\) for all \(x\in D\).
\end{definition}

\begin{axiom}[Small witness axiom]\label{ax:small}
Every passing request with \(\lvert D\rvert\le2\) has a witness.
\end{axiom}

In particular every valid profile occurs. For one argument \(x\) at the same site and of a different role,
any allowed entry may be prescribed since \(M(x,x)\) is blank.
We impose no freshness requirement in this axiom.

This completes the laws on the network. In all, our axioms are
the finite ground structure and supply conditions, validity of
the profiles, symmetry and exact typing of the pair table, the
triangle rule, and the small witness axiom. In particular there
is no clique bound scheme in the axioms. Appendix~\ref{app:axioms}
lists all of them in one place.

%% file: forcing.tex
\section{From two points to every finite set}\label{sec:forcing}

Assume the axioms just given. We first solve the problem of
exposing many tests at once.

\begin{lemma}\label{lem:marks}
For every site \(p>c_0\) and finite set of readers at \(p\),
a state at \(p\) marks every member of that set.
\end{lemma}

\begin{proof}
Proceed by induction on the number \(n\) of readers, simultaneously
at all sites. For \(n\le 2\), prescribe marks from a state at \(p\)
with any tag above \(p\). The readers have blank entries between
them, so the request passes.

Suppose \(n\ge3\). Write the readers as \(x,y_1,\ldots,y_{n-1}\).
Give \(x\) the tag notation \((u,v)\), and write \((r_i,t_i)\)
for the tags of \(y_i\). Choose two lower sites
\(c_0<\ell<s<p\). We will combine \(x\) with \(y_1\).
The intermediate site \(s\) lets us do this while respecting
the restriction to two tags on each reader. A direct
\(\cell{both}(x,y_1)\) might require four distinct tags,
where the reader and selector supply at most three.

At \(s\) take a selector of profile \(\Ctl(s,p,u,d)\),
where \(d\) is any state of profile \(\B(p,u)\). These nodes
exist by the empty request. At this selector realize the following
reader entries, each by a separate singleton request.
\begin{center}
\begin{tabular}{@{}lll@{}}
\toprule
Node at \(s\) & Profile & Entry at \(\Ctl(s,p,u,d)\)\\
\midrule
\(a\) & \(\Rd(s,v,v)\) & \(\cell{both}(x,x)\)\\
\(b_i\) & \(\Rd(s,r_i,t_i)\) & \(\cell{both}(y_i,y_i)\)\\
\bottomrule
\end{tabular}
\end{center}
The selector supplies the tag \(u\) missing from the profile of
\(a\). Now take a selector at \(\ell\) of profile
\(\Ctl(\ell,s,v,d')\) for some state \(d'\) of profile \(\B(s,v)\).
At it take readers \(f_i\) of profile \(\Rd(\ell,r_i,t_i)\).
Prescribe \(\cell{both}(a,b_1)\) at \(f_1\) and
\(\cell{both}(b_i,b_i)\) at the others. The selector now supplies
\(v\), so \(a\) can occur alongside \(b_1\) irrespective of the
tags of \(y_1\).

There are at most \(n-1\) readers \(f_i\). By induction a state
at \(\ell\) marks them all. Its compulsory control entry at the
selector there gives a state at \(s\) marking \(a\) and all \(b_i\).
The latter state's compulsory control entry at the selector at
\(s\) in turn gives a state at \(p\) marking \(x\) and all \(y_i\).
Both implications use the \(\cell{both}\) line of the triangle rule.
\end{proof}

\begin{corollary}\label{cor:lists}
The ground is full.
\end{corollary}

\begin{proof}
Take any job \(j\) and any finite list of inputs. At some positive
site choose a selector of profile \(\G(s,j)\). This site is
independent of all levels inside \(j\), even for a job at \(c_0\). For each input
\(i\) take a reader with entry \(\cell{input}(i)\) there by a
singleton request. By Lemma~\ref{lem:marks} one state marks them
all. Its compulsory entry \(\cell{answer}(j,v)\) has \(F(j,v)\)
by typing. Every corresponding triangle gives \(S(j,v,i)\).
\end{proof}

\begin{lemma}\label{lem:retain}
Fix a state \(d\) and a \(\J\)-selector \(a\) at site \(s\).
For every finite set of readers there, some state of the same
profile as \(d\) marks them all and has at \(a\) the same question
as \(d\).
\end{lemma}

\begin{proof}
Write \(\prof(d)=\B(s,b)\) and \(\prof(a)=\J(s,p,t)\).
Take \(c_0<\ell<s\) and a selector at \(\ell\) of profile
\(\Ctl(\ell,s,b,d)\). At this selector take a reader of profile
\(\Rd(\ell,p,t)\) with entry \(\cell{keep}(a)\). For each requested
reader \(x\) with tags \((u,v)\), take a reader of profile
\(\Rd(\ell,u,v)\) with entry \(\cell{both}(x,x)\) at the same
selector. These are allowed singleton requests. Apply
Lemma~\ref{lem:marks} to the readers at \(\ell\).
The control entry at their common marking state yields the desired
state at \(s\).
\end{proof}

\begin{lemma}\label{lem:copy}
Let \(\rho=(r_1,r_2,r_3)\) consist of three nodes of the same
profile \(Q\) at site \(p\). Given any finite set \(D\) of nodes at
\(p\), there is a node \(z\) of profile \(Q\), distinct from every
\(x\in D\), such that \(M(z,x)\) agrees with the winner for \(\rho\)
at \(x\) whenever one exists.
\end{lemma}

\begin{proof}
Choose \(t,b>p\) so the ordered tags of \(Q\) form a prefix of
\((t,b)\). Choose \(c_0<s<p\) and a selector \(a\) of profile
\(\J(s,p,t)\). By a singleton request take a state \(d\) of
profile \(\B(s,b)\) with \(M(d,a)=\cell{copy}(\rho,r_1)\).
The only argument is \(a\). The diagonal \(M(a,a)\) is blank,
so the triangle test passes even if the references are readers.
The initial result \(r_1\) can serve here. If we later test at
\(x=r_1\), the inequality forces the result to change. This is
why retention keeps just the question.

For each \(x\in D\) take a reader at \(s\) with entry
\(\cell{arg}(x)\) at \(a\). Its two tags can cover those of
\(x\), using arbitrary additional levels above \(p\) as needed.
Apply Lemma~\ref{lem:retain} to \(d,a\) and these readers.
The resulting state still asks for the triple \(\rho\) at \(a\).
The single result in this copy entry therefore has the required profile,
inequalities and winning entries by the triangle rule.
\end{proof}

\begin{proposition}\label{prop:large}
Every passing finite request has a witness outside any additional
finite set.
\end{proposition}

\begin{proof}
First ignore the exclusion set and induct on \(\lvert D\rvert\).
The base cases are the small witness axiom. For a larger set take
three distinct arguments and solve the three restrictions obtained
by deleting each separately. They still pass. Use their witnesses
as the references in Lemma~\ref{lem:copy}, with the original set
\(D\) as test set. The prescribed entry at each \(x\in D\) is a
winner since only one deletion can have removed \(x\). This holds
even for blank entries and for applications with specified results.

Finally let \(r\) be any witness. Apply Lemma~\ref{lem:copy} to
\((r,r,r)\), testing on \(D\) and on every point of the additional
finite set at the same site. The result has every prescribed
entry and is distinct from every excluded point.
\end{proof}

%% file: existence.tex
\section{Constructing the models}\label{sec:existence}

Fix a countable dense order \(P\) with a least point and no last
point, and \emph{any} strictly increasing sequence \((c_i)_{i\in\nn}\)
beginning at its least point. We build the ground first. Then we
hold that entire structure fixed while building the network.

\begin{lemma}\label{lem:groundexist}
There is a countable full ground satisfying the avoidance
bounds~\eqref{avoidance} for this sequence. Its sequence recovered
by Proposition~\ref{prop:names} is exactly the prescribed one.
\end{lemma}

\begin{proof}
Starting from the empty finite ground diagram over \(P\), use
Lemma~\ref{lem:groundage} to meet the individual supply requests
and the three list properties. At each finite stage there are only
countably many requests, since we use finite lists of parameters
and \(P\) is countable. Enumerate the requests over the diagram
at each stage. At stage \(n+1\), meet the first \(n+1\) requests
on each of the lists made through stage \(n\), by successive
finite closed extensions. This includes insertion in the fibre
orders and a request for the initial edge.

In the union, every requested output persists and every finite
tuple of parameters occurs at some stage. All tests on these
arguments are preserved in closed extensions. Thus the union is
full. Any violation of the avoidance bounds would already have
appeared at a finite stage. To identify the recovered sequence,
assume we have reached the prescribed \(c_i\). The bound there
precludes any monochrome of size \(i+3\) except one of colour
\(c_{i+1}\). Lemma~\ref{lem:proposal} gives such a monochrome
in the recovered next colour, proving equality by induction.
\end{proof}

\subsection{Finite extensions of the network}

For this step we use only the list properties of the fixed ground.

\begin{definition}[Boards]\label{def:board}
A \emph{board} is a closed network with finitely many nodes, the
entire ground in the background, and the profile, pair and
triangle laws. The small witness axiom is not required. A request
over a board uses only nodes already on the board as arguments,
parameters, references and specified outputs.
\end{definition}

\begin{lemma}\label{lem:board}
Every passing finite request over a board has a fresh witness
on a finite board extending it.
\end{lemma}

The issue is to fill compulsory entries to nodes outside the
request while preserving the triangle rule. Filling one entry
can itself require new witnesses at higher sites. We therefore
prove a more general statement about partial prescriptions, by
induction on the number of available sites above the current one.

\begin{definition}[Partial prescriptions]\label{def:prescription}
Let \(A\) be a board. A \emph{partial prescription} over \(A\)
consists of a valid profile \(Q\) at a site \(s\), all of whose
nodes lie in \(A\), and for every \(x\in A\) one of the following.
\begin{enumerate}
\item[(F)] A \emph{fixed} entry \(m_x\), possibly blank, of
allowed type at \(Q,\prof(x)\), including the condition on when
blank is permitted.
\item[(P)] A \emph{postponed} application. This consists of the
choice of application (answer, control or copy) allowed at
\(Q,\prof(x)\), together with all
of its data except the result. For an answer fix the job, for a
control fix the state \(d\), and for a copy fix the triple of
references. These data meet the type restrictions, including
agreement with the incident profiles.
\end{enumerate}
All nodes used in these data belong to \(A\). Write \(m_x^0\) for
the fixed entry in case (F), and put \(m_x^0=\blank\) as a
placeholder in case (P). We require that for all \(x,y\in A\) the
entries
\[
                     m_x^0,\quad m_y^0,\quad M(x,y)
\]
pass the triangle rule. A \emph{realization} of the prescription
is a board \(A^+\supseteq A\) with a node \(z\notin A\) of profile
\(Q\) such that \(M(z,x)=m_x\) in case (F), and \(M(z,x)\) is an
application with the prescribed data in case (P).
\end{definition}

We use the placeholder only in testing triangles. In particular a
compulsory entry is never fixed as blank. It is either fixed
nonblank or postponed, so it remains compulsory.

A passing request with profile \(Q\), arguments \(D\) and entries
\(m_x\) gives a partial prescription over \(A\). Keep the specified
entries \(m_x\) for \(x\in D\) as fixed entries. At every other
\(x\in A\) at which the entry is compulsory, postpone the
application. Its data are then determined by the selector
involved, which repeats its job or its state. Fix blank elsewhere.
In particular this allows blank at the optional state--\(\J\)
pairs. Triangles among the fixed entries at \(D\) pass because
the request passes, and every other triangle contains a blank
or a placeholder. A realization is a fresh witness of the request.
Thus Lemma~\ref{lem:board} follows from Lemma~\ref{lem:prescription}, applied
to the set \(I\) of all sites and tags of \(A\) and \(Q\).

\begin{lemma}\label{lem:prescription}
Fix a finite set \(I\subset P\). Let \(A\) be a board all of whose
sites and tags lie in \(I\), and take a partial prescription over
\(A\) whose profile \(Q\) has its site \(s\) and its tags in \(I\).
Then the prescription has a finite realization \(A^+\) all of
whose sites and tags lie in \(I\). Every node of \(A^+\) other than
\(z\) and the nodes of \(A\) lies at a site strictly above \(s\).
\end{lemma}

\begin{proof}
We induct on the number of elements of \(I\) strictly above \(s\),
simultaneously for all boards and all prescriptions with sites
and tags in \(I\).

\fhead{Completions.}
We fill the postponed results one slot at a time. Throughout,
\(A'\supseteq A\) denotes the current board. It is extended only
by \emph{helpers} at sites strictly above \(s\). For a slot
\(x\in A\) in case (P), a \emph{completion} is an entry \(m_x\) of
the prescribed form whose result lies in \(A'\), such that
\begin{equation}\label{eq:slot}
                 m_x,\quad m_y^0,\quad M(x,y)
                    \qquad\text{pass the triangle rule for all }y\in A .
\end{equation}
All lookups in this test are made in \(A'\). For \(x\) in case (F)
put \(m_x=m_x^0\). These fixed entries already pass by the
requirement on the prescription. A test of the
form~\eqref{eq:slot} involves only the three entries displayed and
lookups among nodes named in them. Since every board extension we
make is closed, a completion stays a completion as \(A'\) grows.
The set of slots to fill remains indexed by the original \(A\).

\fhead{Step 1: answers.}
Let \(x\) be a slot postponed as an answer for the job \(j\).
Collect the finitely many inputs \(i\) such that
\(\cell{input}(i)\) occurs as \(m_y^0\) or as \(M(x,y)\) for some
\(y\in A\). The list property of the ground for \(j\) gives one
output \(v\) with \(F(j,v)\) and \(S(j,v,i)\) for all of these
inputs. Put \(m_x=\cell{answer}(j,v)\). In a triangle containing
this entry the only possible obligation arises when the other two
entries are a mark and some \(\cell{input}(i)\), and then the
required conclusion is \(S(j,v,i)\). So \(m_x\) is a completion.
No helper is added.

\fhead{Step 2: controls.}
Let \(x\) be a slot postponed as a control for the state \(d\).
Then \(d\in A\) is a state at some site \(p>s\) with \(p\in I\).
On the current board \(A'\) consider the following partial
prescription with profile \(\prof(d)\).
\begin{itemize}
\item A mark at every reader of \(A'\) at site \(p\).
\item At each \(\J\)-selector \(a\) of \(A'\) at site \(p\), a
fixed blank if \(\qu M(d,a)\) is blank, and otherwise a postponed
copy with the triple \(\qu M(d,a)\).
\item A postponed application at each \(\G\)- and
\(\Ctl\)-selector of \(A'\) at site \(p\).
\item A fixed blank at every other node.
\end{itemize}
This is a partial prescription over \(A'\). The profile is that of
\(d\), so every entry is well typed. The triples
\(\qu M(d,a)\) consist of nodes of \(A'\), since \(A'\) is closed.
The only fixed nonblank entries are marks. A triangle with two
marks has third side between two readers, which is blank, and
every other triangle contains a blank or a placeholder. Fewer
elements of \(I\) lie above \(p\) than above \(s\). By induction we
obtain a realization \(A''\supseteq A'\) with a new state \(z\) at
\(p\), and its helpers lie above \(p\). Put
\(m_x=\cell{control}(d,z)\) and replace \(A'\) by \(A''\).

To see that \(m_x\) is a completion, note that a triangle
containing it has an obligation only when the other two entries
are a mark and either \(\cell{both}(\eta_1,\eta_2)\) or
\(\cell{keep}(a')\). The first requires \(z\) to mark \(\eta_1\) and
\(\eta_2\). The second requires \(\qu M(z,a')=\qu M(d,a')\). By typing,
\(\eta_1,\eta_2\) are readers at \(p\) and \(a'\) is a \(\J\)-selector at
\(p\). They occur in entries of \(A\), so they already lay on the
board when \(z\) was prescribed. Hence \(z\) marks \(\eta_1\) and
\(\eta_2\), and \(z\) has the question of \(d\) at \(a'\).

\fhead{Step 3: copies.}
Let \(x\) be a slot postponed as a copy with the triple
\(\rho=(r_1,r_2,r_3)\). The references have a common profile \(Q'\)
at some site \(p>s\) in \(I\). On the current board \(A'\) consider
the request with profile \(Q'\) that prescribes, at every node
\(w\) of \(A'\) at site \(p\) of a role different from that of
\(Q'\), the winner \(m_w\) for \(\rho\) at \(w\) whenever there is
one.

This request passes. Each winner is an entry of a node of profile
\(Q'\), so it is well typed and supported in \(A'\). Let \(w,w'\)
both carry prescribed entries. Each of \(m_w,m_{w'}\) is attained
at two of the three indices, so a single index \(i\) attains both:
\(M(r_i,w)=m_w\) and \(M(r_i,w')=m_{w'}\). The triangle rule for
\(r_i,w,w'\) on the board \(A'\) shows that
\(m_w,m_{w'},M(w,w')\) pass, since that test depends only on these
three entries and on lookups among nodes named in them.

Turn this request into a partial prescription over \(A'\) by the
rule stated after Definition~\ref{def:prescription}. A compulsory
pair has nonblank entries at all references, so a blank never wins
there, and a compulsory pair without a winner is postponed. By
induction at \(p\) we obtain a realization \(A''\) with a new node
\(z\notin A'\) of profile \(Q'\), and its helpers lie above \(p\).
Put \(m_x=\cell{copy}(\rho,z)\) and replace \(A'\) by \(A''\).

To see that \(m_x\) is a completion, note that a triangle
containing it has an obligation only when the other two entries
are a mark and some \(\cell{arg}(\nu)\). It requires \(z\ne \nu\) and,
if there is a winner for \(\rho\) at \(\nu\), that \(M(z,\nu)\) equals
it. By typing \(\nu\) is a node of \(A\) at site \(p\). Since
\(z\notin A'\), we have \(z\ne \nu\). If \(\nu\) has a role different
from that of \(Q'\), its winner was prescribed. Otherwise the
entries of \(\nu\) with \(r_1,r_2,r_3\) and with \(z\) are all blank,
so the winner is blank and agrees.

\fhead{Step 4: the induction measure.}
Every recursive call is made at a site \(p\in I\) with \(p>s\), for
the profile of a node of \(A'\) at \(p\). So all sites and tags
stay in \(I\), all helpers lie above \(s\), and the number of
elements of \(I\) above the current site strictly decreases.
If no element of \(I\) lies above \(s\), no control or copy slot
can occur, because its data would be a node at a higher site with
labels in \(I\). Then only Step~1 is used. This settles the base
case.

\fhead{Step 5: final insertion.}
After all postponed slots are completed, let \(A'\) be the final
board. Insert a new node \(z\) with profile \(Q\) and entries
\(M(z,x)=M(x,z)=m_x\) for \(x\in A\). Give it blank entries to the
helpers, which lie at higher sites, and to itself. The profile and
pair laws hold by construction. A triangle not containing \(z\) is
unchanged, since its arguments and lookups lie on the closed board
\(A'\). A lookup never involves \(z\), which lies below every node
named in an entry at site \(s\). A triangle containing \(z\) and a
helper has a blank side and passes.

Now take \(x,y\in A\). If \(m_x\) is fixed, then~\eqref{eq:slot}
for \(y\), or the requirement on the prescription when \(m_y\) is
fixed as well, shows that \(m_y,m_x,M(y,x)\) pass. If neither entry
is fixed, both are applications and the triangle passes. The new
board is closed, since every node named by the profile and entries
of \(z\) lies in \(A'\). Thus \(A^+=A'\cup\{z\}\) is the required
realization.
\end{proof}

\begin{proposition}\label{prop:realize}
Every prescribed sequence beginning at \(c_0\) as above occurs
as the recovered sequence of a countable model of the axioms.
\end{proposition}

\begin{proof}
Use the full ground of Lemma~\ref{lem:groundexist}. From an
empty network board meet all passing finite requests
by Lemma~\ref{lem:board}, using the same enumeration over stages
as for the ground. There are countably many choices of all the
parameters, including the ground data. Every passing finite
request in the union uses finitely many nodes. Once these are present the
request passes, by closedness and preservation of all old entries.
It therefore has a witness. All finite structural tests persist
in the union as well. The new sort is infinite since it contains
states at every positive site.
\end{proof}

%% file: sentence.tex
\section{One sentence in a finite language}\label{sec:sentence}

Here we translate the description literally into one-sorted
first-order logic. The result is a single sentence in a finite
relational language. The exact number of symbols plays no role.

Use five unary sort predicates for \(P,X,K,R,Z\), the order
\(<\) on \(P\), a unary predicate for its least point \(c_0\),
and one binary projection predicate. Require the partition,
the strict order conditions, and \(x<y\Rightarrow P(x)\land P(y)\).
Require existence of a least point and, for every object,
\(\operatorname{Bot}(x)\iff P(x)\land\neg\exists y\,(y<x)\).
The projection is the graph of the map onto \(P\) taking
a level to itself, a vertex to its level, a ticket or row to the
\(s\)-coordinate of its instance, and a node to its site. Require
also that the projections of each sort be strictly cofinal in \(P\).
This last condition already follows from vertex supply, the supply of
each allowed ticket and row shape, and the existence of states of
every valid profile. It makes infinitude of every sort explicit.

\subsection*{Encoding the tables}

A format consists of finitely many flags and finitely many
object coordinates called slots. For each flag every slot has a
specified sort or must be padded by the least point. The flags are
indices of formulas and relation symbols. They are never quantified
as elements. The format rules are as follows.
\begin{center}
\begin{tabular}{@{}lcc@{}}
\toprule
Value & Flags & Slots\\
\midrule
One element of a specified sort & \(1\) & \(1\)\\
A choice from an \(m\)-element set & \(m\) & \(0\)\\
Product of formats \((f,a),(g,b)\) & \(fg\) & \(a+b\)\\
Disjoint sum of those formats & \(f+g\) & \(a+b\)\\
\bottomrule
\end{tabular}
\end{center}
In a product use both blocks. In a sum use the block specified
by the flag and pad every slot in the unused block. By induction
the values of a format are in bijection with all correctly sorted
and padded pairs of a flag and a tuple. Here we refer to the
underlying data formats, before any further validity conditions
such as inequalities of levels.

For a function table use the product of argument and value
formats. Take one relation of the resulting arity per flag.
Require every true tuple to be correctly sorted and padded, and
every well-sorted argument to have exactly one output, including
its flag. For a truth-valued table use just the relation on its
argument format, false outside its declared sorts.
For instance the payment record is an empty record or a vertex,
giving two flags and one slot. Each of the finitely many tables
contributes finitely many relations of bounded arity, so the
language is finite.

\subsection*{The finite conjunction}

Quantification over records is a finite conjunction or disjunction
over their flags with ordinary quantification of the slots, guarded
by the corresponding sort and padding tests. Equality compares
flags and all slots. To read a table inside another test, bind its
output and require the appropriate relation. The output axioms
justify the substitution. For each choice of flags of the free
records, these rules give one formula on their slots, uniform
over structures satisfying the order, sort and table conditions.
Binding all the records combines the finitely many cases into
one sentence.

Conjoin the order, projection and table axioms with the translations
of the ground and network laws. For the small witness axiom take
three clauses for zero, one and two distinct arguments. For each,
universally quantify the profile, arguments and prescribed entries.
If they pass the stated tests require a witnessing node. In the
two-argument case the tests include the two diagonal triangles
and both orders of the mixed triangle. The majority test involves
only the three pairs of indices of a triple. The list properties
and the existence of witnesses for larger requests are consequences,
so neither occurs in this conjunction.

Call the resulting sentence \(\Phi\). Every structure constructed
above encodes a model of \(\Phi\), and any model decodes uniquely
to the specified sorts and tables. Conversely, re-encoding the
decoding recovers all relations on \emph{all} tuples, because
every true tuple must have the prescribed format and the projection
is uniquely determined. This rules out additional structure on
malformed arguments. Isomorphisms of the tables and sorted data
are exactly the isomorphisms of the encodings.

%% file: classification.tex
\section{Comparing models}\label{sec:classification}

\subsection{Bounded closure}

We need a uniform bound on how much information must be matched
in a finite comparison. As before, include all of \(P\) at no cost.
Count the other four sorts together.

\begin{lemma}\label{lem:closure}
In every model of \(\Phi\), every set of \(n\) elements outside
\(P\) is contained in a closed diagram whose size is bounded in
terms of \(n\) alone.
\end{lemma}

\begin{proof}
Close the network nodes first. Let \(I\) be the set of their
sites and tags, of size at most \(3n\). In one round add all
nodes in the profiles and pair entries of the nodes present at
the start of the round. Each new node lies at a strictly higher
site than the node or nodes that produced it, and uses only sites
and tags in \(I\).

For clarity, take the union of all rounds. A node in this union
at the \(j\)-th smallest site in \(I\), numbering from zero,
is already present by round \(j\). Indeed, if it was not among
the generators, its producing nodes are at earlier sites and the
assertion follows by induction on \(j\). Hence \(3n\) rounds more
than suffice when \(n>0\). One round increases a size \(b\) to at
most \(2b+4b^2\), since a profile mentions at most one node and
a pair entry at most four. The empty set needs no additions.

Now collect the ground data carried by these nodes, including all
fields of inputs, jobs and answers. A profile contributes at most
six non-order ground elements and a pair entry at most eight.
These elements, together with the original ground elements, do
not produce more nodes. From \(a\) ground elements, ground closure
takes at most \(3a+a^2\) elements, counting projections and payment
records. This proves the bound.
\end{proof}

\subsection{Extending a comparison}

For two models write \(c_i,c_i'\) for the respective recovered
sequences. A match consists of an order isomorphism \(f:P\to P'\)
and a bijection between two finite closed diagrams preserving
all sorts and table data in both directions, with order labels
carried by \(f\). In particular it preserves the entire induced
relational structure on the displayed elements and all order
points. Padded slots cause no problem since \(f(c_0)=c_0'\).

\begin{lemma}\label{lem:extend}
Suppose \(f(c_i)=c_i'\) for all \(i<m\). If the source diagram of
a match is enlarged within its model to a closed diagram of size
at most \(m\), the
match extends to that diagram with the same \(f\). The same holds
with the two sides interchanged.
\end{lemma}

\begin{proof}
Transport the enlarged data along \(f\). Of the tests on these
data, only avoidance uses the external sequence. We first check the
avoidance bounds of the target sequence on the ground part.
A violation at \(c_i'\) requires \(i+3\) vertices there.
If \(i+3\le m\), both \(c_i\) and \(c_{i+1}\) are matched by \(f\)
with their respective counterparts. Thus the source would have
the same violation. If \(i+3>m\) there are too few vertices.
All other local ground constraints are preserved automatically.
The target ground is full by Corollary~\ref{cor:lists}. Apply
Lemma~\ref{lem:groundfull} there over the previously matched
ground elements. This places the enlarged ground part.

Now add the remaining nodes, in decreasing order of site,
breaking ties arbitrarily. At the current site prescribe the
profile and all entries to previously placed nodes of different
roles at that site. Every node used as a parameter or a result
in these entries has strictly higher site and is already placed.
Every pair lookup on higher nodes agrees with the source, since
their entries have already been matched. All ground tests agree
by closedness of the enlarged ground part. Hence the prescribed
data pass the local request test. By Proposition~\ref{prop:large}
a witness exists outside the finite set of already placed nodes.
The entries to nodes of the same role or at other sites are
necessarily blank. This completes the extension. Replacing \(f\)
by \(f^{-1}\) gives the other direction.
\end{proof}

\subsection{Completeness and the count}

\begin{proof}[Proof of Theorem~\ref{thm:main}]
The sentence has a countable model by Proposition~\ref{prop:realize}
and every model is infinite by the order axioms.

Consider two countable models, and fix a game length \(k\).
Choose a nondecreasing bound \(\beta(n)\ge n\) from
Lemma~\ref{lem:closure}. Starting with \(m_0=0\), let
\(m_{j+1}=\beta(m_j+1)\) and \(m=m_k\). Choose an order isomorphism
\(f\) matching the least points and matching \(c_i\) with
\(c_i'\) for \(i<m\). This is possible
by the countable dense order theorem applied to the finitely many
intervals and the final open ray.

Begin with \(f\) alone. After \(j\) moves maintain a match of
size at most \(m_j\) containing all chosen elements. For an order
point use the prescribed correspondence. For another element
on either side adjoin it to the current diagram on that side,
close within the bound \(m_{j+1}\), and apply
Lemma~\ref{lem:extend}. At the end every atomic formula on the
chosen tuples agrees, so this wins the \(k\)-round comparison
game. After \(j\) moves, formulas on the chosen tuple of rank
at most \(k-j\) agree. Indeed, induct on the formula. The atomic
and Boolean steps are immediate, and at an existential quantifier
one plays a witness on the side on which it exists. Applying this
at \(j=0\) gives agreement on sentences of rank at most \(k\).
Since \(k\) was arbitrary,
all countable models are elementarily equivalent.

Every infinite model in this finite language has a countable
elementary substructure by downward L\"owenheim--Skolem.
Consequently all models agree on every sentence. This proves
completeness.

Finally, isomorphisms preserve the sequence point by point
between models by the clique maxima of Proposition~\ref{prop:names}.
Thus the three possibilities for \(U\) in Section~\ref{sec:intro}
are isomorphism invariants. On \(\{c_0\}+\mathbb Q\) each occurs.
For \(i\ge1\) take \(c_i=i\), or \(c_i=-1/i\), or a strictly
increasing rational sequence converging to \(\sqrt 2\) from below.
Apply Proposition~\ref{prop:realize} to each sequence.

For two countable models in the same case, choose \(f\) matching
the \emph{entire} sequences, using the order classification of
Section~\ref{sec:intro}. Lemma~\ref{lem:extend} now applies with no
bound on the size of a finite enlargement. Enumerate the elements
outside the orders on both sides. Alternately include the first
still unmatched element of each enumeration, closing and extending
each time. The union is an isomorphism. This proves that the
count is exactly three.
\end{proof}

%% file: maps.tex
\section{Homomorphisms}\label{sec:maps}

For the sentence \(\Phi\) of Section~\ref{sec:sentence}, a
homomorphism is any map
preserving true relation instances. It may \emph{a priori}
identify elements. An elementary embedding preserves and reflects
all formulas on tuples.

\begin{lemma}\label{lem:faithful}
Every homomorphism between models of \(\Phi\) is injective,
reflects the relations and takes each distinguished level to
the corresponding level.
\end{lemma}

\begin{proof}
Let \(f:M\to N\) be a homomorphism. It respects the sorts by
the sort predicates and fixes the least point in the sense
\(f(c_0)=c'_0\). The strict order on \(P\) forces injectivity
there. Every table lookup with an object or record value
transports under \(f\). Indeed, the relation instance for that
lookup stays true, so functionality in \(N\) gives the same
flag and all the transported fields, with the same padding.
This argument uses only preservation so far.

Distinct vertices in different fibres thus stay in different
fibres. Those in the same fibre are separated by the strict
order there. This order is also reflected, since the fibre
orders are linear and there are no comparisons across fibres.

\fhead{Tickets and rows.}
For any valid job \(j\) and any \(v\) satisfying \(F(j,v)\),
some network entry is \(\cell{answer}(j,v)\). At a positive site
take a selector for the job and request a state with this entry
there. The singleton request passes by typing.

Take different tickets \(k,l\) and let \(b\) be their actual
link bit. Use the ticket program with reference \(k\) and
the instruction to have bit \(b\) to \(l\). The output \(k\)
passes the fixed test, so the corresponding answer occurs.
Its image is an answer with reference and output \(f(k)\)
and with the same bit to \(f(l)\). The fixed test in \(N\)
therefore gives \(f(k)\ne f(l)\) and reflects the bit, even
for zero. On the diagonal the bit is zero in both models.
For two different rows use the first as its own reference
and output, with the instruction to differ from the second.
The transported answer again forces distinct images.

\fhead{Network nodes.}
Suppose two distinct nodes have the same image. Their sites agree
by the projection and injectivity on \(P\), and their profile
flags agree. In particular they have the same role. We obtain a
contradiction by finding a node with a nonblank entry to the
first and a blank to the second.

Use the following requests at their site \(s\), with the notation
of Section~\ref{sec:positions}. In each row choose \(u>s\),
and take \(u>p\) in the last two.
\begin{center}
\begin{tabular}{@{}lll@{}}
\toprule
First profile & Requested profile & Entry to the first\\
\midrule
\(\B(s,b)\) & \(\Rd(s,u,u)\) & \(\cell{mark}\)\\
\(\Rd(s,v,w)\) & \(\B(s,u)\) & \(\cell{mark}\)\\
\(\G(s,j)\) & \(\Rd(s,u,u)\) & \(\cell{input}(x)\) for any vertex \(x\)\\
\(\J(s,p,t)\) & \(\Rd(s,u,u)\) & \(\cell{arg}(z)\) with \(\prof(z)=\B(p,u)\)\\
\(\Ctl(s,p,t,d)\) & \(\Rd(s,u,u)\) &
   \(\cell{both}(z,z)\) with \(\prof(z)=\Rd(p,u,u)\)\\
\bottomrule
\end{tabular}
\end{center}
The higher nodes exist by empty requests. Blanks to the second
node are allowed, and the entry between the two old nodes is
blank by their equal roles. All triangle tests pass. The two
prescribed flags would have to agree in the image, which is
impossible.

Injectivity now also gives reflection of the function graphs.
For a true tuple in the image, its argument sorts are correct
already in the source. The corresponding source lookup transports
to the unique target value. Its flag and fields must therefore
be the ones in the tuple, by injectivity. The same reasoning
applies to the projection and padding. Together with the two
orders, the link bit and the unary predicates, this accounts
for every symbol.

Finally suppose \(f(c_i)=c'_i\). A monochrome of colour
\(c_{i+1}\) and size \(i+3\) over \(c_i\) exists by
Lemma~\ref{lem:proposal}. Its image has the same size and
colour \(f(c_{i+1})\). The only possible such colour at
\(c'_i\) is \(c'_{i+1}\). Induction on \(i\), starting at
\(c_0\), gives the assertion at all levels.
\end{proof}

\begin{proof}[Proof of Theorem~\ref{thm:core}]
First let \(M,N\) be countable and \(f:M\to N\) a homomorphism.
Fix a finite parameter tuple and a quantifier rank \(k\).
Close the non-order elements of the tuple in \(M\) by
Lemma~\ref{lem:closure}. Let \(m_0\) be the size of this diagram
outside \(P\) and take \(m=m_k\) by the same recursion as in
the proof of Theorem~\ref{thm:main}.

In the order of \(M\) collect the order parameters, the levels
in all table fields on the diagram's non-order elements, the
least point and the first \(m\) names. This is a finite set.
The restriction of \(f\) to it extends to an isomorphism of
the two level orders by the countable dense order theorem.
Use this isomorphism on the levels and \(f\) on the displayed
non-order elements. By Lemma~\ref{lem:faithful} this gives a
match carrying the parameters to their images and aligning the
first \(m\) names. Play the \(k\)-round game from this match
using Lemma~\ref{lem:extend}. The formula induction gives
agreement on all formulas of rank at most \(k\) at this tuple.
Both the tuple and \(k\) were arbitrary.

In general take a countable elementary substructure \(M_0\) of \(M\)
containing the tuple, then a countable elementary substructure
of \(N\) containing \(f[M_0]\). The restriction is a
homomorphism between these countable models. Agreement at the
tuple follows first there and then in the original models by
elementarity. This proves the theorem.
\end{proof}

%% file: spectrum.tex
\section{Every finite count from three onward}\label{sec:spectrum}

A point at the cut can have different colours. Vaught describes
this idea for Ehrenfeucht's example~\cite[p.~319]{V}. Here we
must ensure that all the recovered \(c_i\) have the same colour.
We do this with a single predicate for the domain on which the
entire construction operates.

\begin{corollary}\label{cor:many}
Every integer \(n\ge3\) occurs as the number of countable
models up to isomorphism of a complete consistent theory
axiomatized by one sentence in a finite relational language.
All models are infinite, and we can require every homomorphism
between models to be elementary.
\end{corollary}

\begin{proof}
Write \(n=k+3\). Use new unary symbols \(B,E_1,\ldots,E_k\)
partitioning the domain. Require \(B\) nonempty. Relativize
\(\Phi\) to \(B\), and require every argument of each true old
relation instance to belong to \(B\). Write \(P\) for the old
level sort in \(B\).

On \(\hat P=P\cup E_1\cup\cdots\cup E_k\) put a new strict linear
order \(\prec\) with no last point. Require it to be false off
\(\hat P^2\), to agree with the old order on \(P\), and to have
the old least point as its least point. Call \(P\) colour zero
and \(E_i\) colour \(i\). Require a point of each colour strictly
between any two ordered points of \(\hat P\). For fixed \(k\) these
are finite first-order requirements.

\fhead{The invariant.}
The \(c_i\) are recovered from \(B\) and have colour zero.
Write \(\hat U=\{d\in \hat P\mid c_i\prec d\text{ for every }i\}\).
Its alternatives are
\[
   \underbrace{\text{empty}}_{1}
   \qquad
   \underbrace{\text{nonempty without a least point}}_{1}
   \qquad
   \underbrace{\text{least point of colour }j,\quad 0\le j\le k}_{k+1}.
\]
For example, at \(k=1\) a least point of colour one is invisible
in the old tail \(P\cap \hat U\). The latter is then nonempty
without a least point, just as when \(\hat U\) itself has none.
The new order distinguishes the two cases.

Each alternative occurs. Partition a copy of \(\mathbb Q\) into
\(k+1\) dense colours by enumerating pairs of open rational
intervals and colours, assigning to each pair a fresh point of
the interval and colouring any unused points zero. Take the
ordered sum over \(i\in\mathbb N\) of a point \(c_i\) of colour
zero followed by a copy of this coloured order. Append nothing,
a fresh copy alone, or a point of a specified colour followed by
a fresh copy. The colour-zero suborder is dense with least point
\(c_0\) and no last point. Use Proposition~\ref{prop:realize}
on that suborder with the indicated sequence. The remaining
colours supply the \(E_i\).

\fhead{Isomorphisms.}
In the countable case the invariant determines the coloured order
with the \(c_i\) named. Match the names and the least point of
the tail, if there is one. The intervening open intervals and any remaining
nonempty tail have no endpoints and have every colour dense.
Two such pieces are isomorphic by back and forth. The cut in
a finite match admits a new point of any requested colour,
also on an open ray. The isomorphisms on the pieces fit together.
In particular, the resulting map on \(P\) preserves all the
names. The unbounded comparison in Section~\ref{sec:classification}
extends this prescribed order map to an isomorphism on \(B\).
The two maps agree throughout the intersection \(P\), so their
union is an isomorphism. Conversely an isomorphism preserves
each name, the order and the colours, hence the invariant.

\fhead{Formulas.}
Let \(M,M'\) be countable models, possibly in different cases,
and fix a game length \(\ell\). Let \(m=m_\ell\) be the bound from the
proof of Theorem~\ref{thm:main} for this \(\ell\). The coloured
orders \(\hat P\) and \(\hat P'\) are countable, have a least point of colour
zero, have no last point, and have every colour dense between any
two points. A finite colour-preserving increasing match taking
least point to least point therefore extends to a colour
preserving isomorphism of the whole orders, by the interval
argument above. Choose such an isomorphism \(g\colon \hat P\to \hat P'\)
with \(g(c_i)=c'_i\) for all \(i<m\). Its restriction to \(P\)
is an order isomorphism \(f\colon P\to P'\) matching the first
\(m\) names, as required in that proof.

Play the comparison game of length \(\ell\) as follows. A move in
\(\hat P\) or \(\hat P'\) is answered by \(g\) or \(g^{-1}\). A move in
\(B\setminus P\) or \(B'\setminus P'\) is answered exactly as in
the proof of Theorem~\ref{thm:main}, using
Lemma~\ref{lem:extend} with this fixed \(f\). After \(\ell\) moves
the chosen tuples agree on all atomic formulas. The sort
predicates, \(\prec\) and the colours are preserved by \(g\). The
old relations are preserved on tuples from \(B\) by the match of
Section~\ref{sec:classification}, which uses the same map \(f\) on
\(P\). On a tuple with an entry outside \(B\) the old relations are
false on both sides. Equality is preserved because both maps are
injective and the parts \(B\setminus P\) and \(\hat P\) are disjoint.
Induction on formulas, as in Section~\ref{sec:classification},
gives agreement on sentences of rank at most \(\ell\). Hence all
countable models are elementarily equivalent. Every model is
infinite since \(B\) is, and downward L\"owenheim--Skolem then
gives completeness.

For a homomorphism between countable models, the map on \(B\)
preserves all the old data and the names by
Lemma~\ref{lem:faithful}. On \(\hat P\) it is a colour-preserving
order embedding. In the argument of Section~\ref{sec:maps}
with a finite tuple, extend its map on the required finite set
of levels \emph{and} all the tuple's points in \(\hat P\) to a
colour isomorphism. Play the same game with that correspondence.
This gives formula agreement at the tuple, which again passes
to arbitrary models by restriction to countable elementary
substructures.
\end{proof}

\begin{remark}\label{rem:spectrum}
For complete consistent theories in countable languages with only
infinite models, the possible finite numbers of countable models
are therefore exactly \(1,3,4,5,\ldots\), even when one requires a
single sentence in a finite relational language. Downward
L\"owenheim--Skolem excludes zero, Vaught's theorem
\cite[Theorem~6.1]{V} excludes two, the theory of dense linear
orders without endpoints gives one, and
Corollary~\ref{cor:many} gives every \(n\ge3\).
\end{remark}

%% file: axioms.tex
\section{The axioms in one place}\label{app:axioms}

For the reader's convenience we list every conjunct of \(\Phi\),
grouped as in the text. Each item is stated in full at the place
cited. Nothing here adds to or changes those statements.

\begin{enumerate}[label=(A\arabic*),leftmargin=2.6em]
\item \emph{Sorts and order} (Section~\ref{sec:sentence}). The five
sorts \(P,X,K,R,Z\) partition the domain. The relation \(<\) is a
strict dense linear order on \(P\), false off \(P\), with a least
point \(c_0\), named by a unary predicate, and no last point. The
projection is the graph of the map to \(P\) described there, and
the projections of each sort are strictly cofinal in \(P\).
\item \emph{Tables} (Section~\ref{sec:sentence}). Every true tuple
of a table relation is correctly sorted and padded. Every
well-sorted argument of a function table has exactly one output,
including its flag.
\item \emph{Fibres and colours} (Definition~\ref{def:ground}). The
level map sends \(X\) onto \(P\). Each fibre \(X_s\) is a dense
linear order without endpoints, with no order comparisons between
different fibres. The colour table is total and symmetric on
\(X^2\), with value \(c_0\) on loops and between fibres. The graph
\(W_{c_0}\) has an edge and no triangle.
\item \emph{Tickets, rows and supply} (Definition~\ref{def:ground}).
Tickets and rows have the projections described there. There is a
ticket of every permitted projection and a row of every permitted
projection.
\item \emph{Links, records and the payment rule}
(Definition~\ref{def:ground}). The link graph \(\Lambda\) on
tickets is simple. Each record \(L(w,k)\) is zero or a payment of
the type given by the kind of \(k\), and it is zero across
instances. A \kind{grow} payment lies in \(Y\). The payment rule
holds for every pair of marked tickets at a row.
\item \emph{Profiles} (Definition~\ref{def:nodes}). Every node has
a valid profile at a positive site, with the additional
requirements of the table of profiles.
\item \emph{The pair table} (Definition~\ref{def:pairs}). The table
\(M\) is symmetric and total. Its entries are exactly typed: blank
unless the two nodes have different roles and the same site,
nonblank where marked compulsory, and subject to the listed
restrictions. These include strict ascent and the inheritance of
sites and tags.
\item \emph{The triangle rule} (Definition~\ref{def:triangle})
holds for every state, reader and selector at a common site.
\item \emph{The small witness axiom} (Axiom~\ref{ax:small}).
Every passing request with at most two arguments has a witness.
\end{enumerate}

The list properties of the three programs (Corollary~\ref{cor:lists}),
the existence of witnesses for larger requests
(Proposition~\ref{prop:large}), the clique bounds at the named
levels and the avoidance bounds (Proposition~\ref{prop:names}) are
consequences of these axioms. None of them is an axiom.

%% file: signature.tex
\section{The signature and the axioms in full}\label{app:signature}

This appendix writes out the sentence \(\Phi\) of
Section~\ref{sec:sentence}. We first list its \(75\) relation
symbols, then the finitely many formulas whose conjunction is
\(\Phi\). All of them restate definitions in the text.

\subsection{The signature}\label{app:symbols}

The language has equality and the following relation symbols, and
no function or constant symbols. The third column shows how we write the
atomic formula. The letters \(s,r,q,v\) stand for levels, \(x,y,e\)
for vertices, \(k\) for tickets, \(w\) for rows and \(z\) for nodes.
\begin{center}
\begin{tabular}{@{}llllr@{}}
\toprule
Symbols & Arity & Written & Meaning & Number\\
\midrule
\(P,X,K,R,Z\) & \(1\) & \(P(u)\), \(u\in P\), etc. & the five sorts & \(5\)\\
\(\mathrm{Bot}\) & \(1\) & \(u=c_0\) & the least level & \(1\)\\
\(<\) & \(2\) & \(s<r\) & order of levels & \(1\)\\
\(\mathrm{Proj}\) & \(2\) & \(\operatorname{proj}(u)=s\) & projection to \(P\) & \(1\)\\
\midrule
\(\mathrm{Lev}\) & \(2\) & \(\operatorname{lev}(x)=s\) & level of a vertex & \(1\)\\
\(<_X\) & \(2\) & \(x<_X y\) & order in the fibres & \(1\)\\
\(\mathrm{Col}\) & \(3\) & \(H(x,y)=v\) & colour table & \(1\)\\
\(\mathrm{Tic}_\delta\) & \(5\) & \(\operatorname{tic}(k)=\delta(s,r,e,x)\) &
  shape of a ticket & \(3\)\\
\(\mathrm{Row}\) & \(5\) & \(\operatorname{row}(w)=(s,r,e,q)\) &
  shape of a row & \(1\)\\
\(\Lambda\) & \(2\) & \(\Lambda(k,k')\) & link graph & \(1\)\\
\(\mathrm{Pay}_0,\mathrm{Pay}_1\) & \(3\) & \(L(w,k)=0\), \(L(w,k)=\pi\) &
  payment record & \(2\)\\
\midrule
\(\mathrm{Prof}_f\) & \(32\) & \(\prof(z)=Q\) & profile of a node & \(13\)\\
\(\mathrm{Pair}_f\) & \(43\) & \(M(z,z')=m\) & pair table & \(44\)\\
\bottomrule
\end{tabular}
\end{center}
Here \(\delta\) ranges over the kinds \(\kind{low},\kind{up},\kind{grow}\).
The flags \(f\) in the last two rows are the forms of a profile \(Q\)
and of an entry \(m\) in the next table. In it \(\pi\) is a vertex and
\(\theta\) is a \emph{payment record}, which has the two forms \(0\)
and \(\pi\).
\begin{center}
\begin{tabular}{@{}lp{.62\textwidth}rr@{}}
\toprule
Record & Forms & Flags & Slots\\
\midrule
Row instruction & \(\cell{ne}(w)\), \(\cell{rec}(k,\theta)\) & \(3\) & \(3\)\\
Ticket instruction & \(\cell{ne}(k)\), \(\cell{bit}_0(k)\), \(\cell{bit}_1(k)\),
  \(\cell{rec}(w,\theta)\) & \(5\) & \(4\)\\
Job \(j\) & \(\cell{main}(s,r,e,a,b,y,v,x^-,x^+)\),
  \(\cell{row}(w_0,\iota)\), \(\cell{tic}(k_0,\iota)\) & \(9\) & \(18\)\\
Output \(o\) & \(\cell{main}(w,z)\) with \(z\in X\), \(\cell{row}(w)\),
  \(\cell{tic}(k)\) & \(3\) & \(4\)\\
Input \(i\) & a vertex, a ticket, a row instruction, a ticket instruction &
  \(10\) & \(9\)\\
\midrule
Profile \(Q\) & \(\B(s,b)\), \(\Rd(s,u,v)\), \(\J(s,p,t)\),
  \(\Ctl(s,p,t,d)\), \(\G(s,j)\) & \(13\) & \(31\)\\
Entry \(m\) & \(\blank\), \(\cell{mark}\), \(\cell{input}(i)\), \(\cell{arg}(x)\),
  \(\cell{both}(x,y)\), \(\cell{keep}(a)\), \(\cell{answer}(j,o)\),
  \(\cell{control}(d,z)\), \(\cell{copy}(r_1,r_2,r_3,z)\) & \(44\) & \(41\)\\
\bottomrule
\end{tabular}
\end{center}
In \(\cell{row}(w_0,\iota)\) the letter \(\iota\) is a row instruction and in
\(\cell{tic}(k_0,\iota)\) it is a ticket instruction. In the last two
lines \(d,z,a,r_1,r_2,r_3\) and the arguments of \(\cell{arg}\) and
\(\cell{both}\) are nodes, and the remaining letters of profiles are levels.

The slots of a record are ordered as in Section~\ref{sec:sentence}. The
blocks of the alternatives come one after another, in the order in which
the forms are listed, and each block has its slots in the displayed order.
The two instructions \(\cell{bit}_0,\cell{bit}_1\) share one block, and so
do the two forms of \(\cell{rec}\), the payment slot being padded
in \(\cell{rec}(\cdot,0)\). Slots of unused blocks are padded by \(c_0\).
For instance
\[
\begin{aligned}
 \prof(z)=\Rd(s,u,v)\quad&\text{is}\quad
 \mathrm{Prof}_{\Rd}(z,\;c_0,c_0,\;s,u,v,\;c_0,\ldots,c_0),\\
 M(z,z')=\cell{arg}(x)\quad&\text{is}\quad
 \mathrm{Pair}_{\cell{arg}}(z,z',\;
   \underbrace{c_0,\ldots,c_0}_{9},\;x,\;\underbrace{c_0,\ldots,c_0}_{31}) .
\end{aligned}
\]
An argument \(c_0\) in an atomic formula means a variable \(u\) bound
with the condition \(\mathrm{Bot}(u)\).

\subsection{Conventions}\label{app:conventions}

Lower case letters are variables of the sorts just given, so their
quantifiers are relativized to these sorts. We write \(s\le q\) for
\(s<q\lor s=q\). A quantifier over a record is a finite conjunction or
disjunction over its flags, with quantifiers over its active slots. Thus
\(\forall\theta\,\varphi(\theta)\) is
\(\varphi(0)\land\forall\pi\,\varphi(\pi)\), and \(\forall j\) is a
conjunction of nine formulas. Two records are equal if their flags are
the same and their slots are equal. A formula defined by cases on the flags of
its arguments is one formula for each choice of flags.
A table value in an argument place, such as \(\varphi(M(x,y))\),
abbreviates \(\exists m\,(M(x,y)=m\land\varphi(m))\). Free variables of
a displayed axiom are universally quantified.

\subsection{Sorts, order and tables}

\begin{enumerate}[label=(S\arabic*),leftmargin=2.9em]
\item Every element satisfies exactly one of \(P,X,K,R,Z\).
\item \(u<v\to P(u)\land P(v)\), \(\ \neg\,s<s\),
  \(\ s<r\land r<q\to s<q\),
  \(\ s<r\lor s=r\lor r<s\),\\
  \(s<r\to\exists q\,(s<q\land q<r)\), \(\ \exists q\,(s<q)\).
\item \(\exists u\,\mathrm{Bot}(u)\), and
  \(\mathrm{Bot}(u)\leftrightarrow P(u)\land\neg\exists v\,(v<u)\) for every element \(u\).
\item For every element \(u\) and every \(s\), \(\operatorname{proj}(u)=s\) holds
  if and only if one of the following does:
  \(u\in P\) and \(u=s\); \(\operatorname{lev}(u)=s\);
  \(\operatorname{tic}(u)=\delta(s,r,e,x)\) for some \(\delta,r,e,x\);
  \(\operatorname{row}(u)=(s,r,e,q)\) for some \(r,e,q\);
  \(\prof(u)=Q\) for some \(Q\) with first coordinate \(s\).
  Also \(\mathrm{Proj}(u,v)\to P(v)\) for all elements \(u,v\).
\item \(\bigwedge_{S\in\{P,X,K,R,Z\}}\forall s\,\exists u\,\exists r\,
  \bigl(S(u)\land\operatorname{proj}(u)=r\land s<r\bigr)\).
\item For every symbol \(T_f\) of the last two groups of the first
  table, \(T_f(\bar u)\) implies that each \(u_i\) has the sort
  prescribed for its place by the flag \(f\), or is \(c_0\) if the
  place is padded.
\item For each table \(T\) other than \(<_X\) and \(\Lambda\), and each
  tuple \(\bar a\) of the argument sorts, there is exactly one
  pair of a flag \(f\) and a tuple \(\bar u\) with \(T_f(\bar a,\bar u)\).
\end{enumerate}
In first-order form, (S7) is the conjunction of
\(\bigvee_f\exists\bar u\,T_f(\bar a,\bar u)\), of
\(T_f(\bar a,\bar u)\land T_f(\bar a,\bar u')\to\bar u=\bar u'\) for
every flag \(f\), and of
\(\neg(T_f(\bar a,\bar u)\land T_g(\bar a,\bar u'))\) for \(f\ne g\).

\subsection{The ground}

Abbreviate
\[
\begin{aligned}
 \operatorname{pair}(x,y)&:\ x\ne y\land\operatorname{lev}(x)=\operatorname{lev}(y),
 &\qquad \operatorname{col}(x,y,v)&:\ \operatorname{pair}(x,y)\land H(x,y)=v,\\
 W(x,y)&:\ \operatorname{col}(x,y,c_0),
 & \operatorname{inst}(s,r,e)&:\ s<r\land\operatorname{lev}(e)=r .
\end{aligned}
\]
For the three kinds define the domain, the target and the condition of the
payment rule by
\begin{center}
\begin{tabular}{@{}llll@{}}
\toprule
\(\delta\) & \(\operatorname{dom}_\delta(s,e,x)\) &
 \(\operatorname{tgt}_\delta(s,e,\pi)\) &
 \(\operatorname{need}_\delta(s,r,q,x,x')\)\\
\midrule
\(\kind{low}\) & \(\operatorname{lev}(x)=s\) & \(\operatorname{lev}(\pi)=s\) &
  \(q=s\lor H(x,x')\ne q\)\\
\(\kind{up}\) & \(W(e,x)\) & \(\operatorname{lev}(\pi)=s\) &
  \(q=r\land W(x,x')\)\\
\(\kind{grow}\) & \(\operatorname{lev}(x)=s\) & \(W(e,\pi)\) &
  \(s<q\land(r<q\lor W(x,x'))\)\\
\bottomrule
\end{tabular}
\end{center}
Let \(\operatorname{pp}(w,k,k',\theta,\theta')\) say that the payment rule
allows the records \(\theta,\theta'\) for two linked tickets of the shapes of
\(k,k'\) at a row of the shape of \(w\). That is, it is the conjunction over
\(\delta\) of
\[
\begin{aligned}
 \forall s,r,e,q,x,x',\pi,\pi'\ \bigl[\,
 &\operatorname{row}(w)=(s,r,e,q)\land
  \operatorname{tic}(k)=\delta(s,r,e,x)\land
  \operatorname{tic}(k')=\delta(s,r,e,x')\\
 &\land x\ne x'\land\operatorname{need}_\delta(s,r,q,x,x')
  \land\theta=\pi\land\theta'=\pi'\ \to\ W(\pi,\pi')\,\bigr].
\end{aligned}
\]
Let \(\operatorname{can}(w,k,\theta)\) say that \(w,k\) have the same
instance and \(\theta\) is a permitted record there:
\[
\begin{aligned}
 \exists s,r,e,q,x\ \bigvee_\delta\bigl[\,
  \operatorname{row}(w)=(s,r,e,q)&\land\operatorname{tic}(k)=\delta(s,r,e,x)\\
  &\land\forall\pi\,(\theta=\pi\to\operatorname{tgt}_\delta(s,e,\pi))\,\bigr].
\end{aligned}
\]

\begin{enumerate}[label=(G\arabic*),leftmargin=2.9em]
\item \((x<_Xy\lor y<_Xx)\leftrightarrow\operatorname{pair}(x,y)\), \(\
  x<_Xy\land y<_Xz\to x<_Xz\) for \(z\in X\).
\item \(\exists y\,(y<_Xx)\), \(\ \exists y\,(x<_Xy)\), \(\
  x<_Xy\to\exists z\in X\,(x<_Xz\land z<_Xy)\), \(\ \exists x\,(\operatorname{lev}(x)=s)\).
\item \(H(x,y)=H(y,x)\), \(\ \neg\operatorname{pair}(x,y)\to H(x,y)=c_0\).
\item \(\exists x,y\,\bigl(\operatorname{lev}(x)=c_0\land W(x,y)\bigr)\), and
  \(\neg\bigl(\operatorname{lev}(x)=c_0\land W(x,y)\land W(x,z)\land W(y,z)\bigr)\)
  for \(z\in X\).
\item \(\exists k\,\bigl(\operatorname{tic}(k)=\delta(s,r,e,x)\bigr)
  \leftrightarrow\operatorname{inst}(s,r,e)\land\operatorname{dom}_\delta(s,e,x)\),
  for each \(\delta\).
\item \(\exists w\,\bigl(\operatorname{row}(w)=(s,r,e,q)\bigr)
  \leftrightarrow\operatorname{inst}(s,r,e)\land s\le q\).
\item \(\neg\Lambda(k,k)\), \(\ \Lambda(k,k')\to\Lambda(k',k)\).
\item \(L(w,k)=\pi\to\operatorname{can}(w,k,\pi)\).
\item \(\Lambda(k,k')\to\operatorname{pp}\bigl(w,k,k',L(w,k),L(w,k')\bigr)\).
\end{enumerate}

\subsection{The tests of the programs}

These formulas enter the axioms only through the network. First
we define when an instruction \(\iota\) is \emph{legal} for an element, when
it \emph{holds} there, and when two instructions are \emph{compatible} for the
shape of a reference. The formulas for a row are
\[
\begin{aligned}
 \operatorname{leg}(w,\cell{ne}(w'))&:\ \top, &
 \operatorname{hold}(w,\cell{ne}(w'))&:\ w\ne w',\\
 \operatorname{leg}(w,\cell{rec}(k,\theta))&:\ \operatorname{can}(w,k,\theta), &
 \operatorname{hold}(w,\cell{rec}(k,\theta))&:\
   \operatorname{can}(w,k,\theta)\land L(w,k)=\theta,
\end{aligned}
\]
\[
 \operatorname{cmp}\bigl(w;\cell{rec}(k,\theta),\cell{rec}(k',\theta')\bigr):\
 (k=k'\to\theta=\theta')\land
 \bigl(\Lambda(k,k')\to\operatorname{pp}(w,k,k',\theta,\theta')\bigr).
\]
The formulas for a ticket are
\[
\begin{aligned}
 \operatorname{leg}(k,\cell{ne}(k'))&:\ \top, &
 \operatorname{hold}(k,\cell{ne}(k'))&:\ k\ne k',\\
 \operatorname{leg}(k,\cell{bit}_b(k'))&:\ \top, &
 \operatorname{hold}(k,\cell{bit}_1(k'))&:\ k\ne k'\land\Lambda(k,k'),\\
 && \operatorname{hold}(k,\cell{bit}_0(k'))&:\ k\ne k'\land\neg\Lambda(k,k'),\\
 \operatorname{leg}(k,\cell{rec}(w,\theta))&:\ \operatorname{can}(w,k,\theta), &
 \operatorname{hold}(k,\cell{rec}(w,\theta))&:\
   \operatorname{can}(w,k,\theta)\land L(w,k)=\theta,
\end{aligned}
\]
\[
\begin{aligned}
 \operatorname{cmp}\bigl(k;\cell{bit}_0(k'),\cell{bit}_1(k'')\bigr),\
 \operatorname{cmp}\bigl(k;\cell{bit}_1(k'),\cell{bit}_0(k'')\bigr)&:\ k'\ne k'',\\
 \operatorname{cmp}\bigl(k;\cell{rec}(w,\theta),\cell{rec}(w',\theta')\bigr)&:\
   w=w'\to\theta=\theta',\\
 \operatorname{cmp}\bigl(k;\cell{bit}_1(k'),\cell{rec}(w,\theta)\bigr),\
 \operatorname{cmp}\bigl(k;\cell{rec}(w,\theta),\cell{bit}_1(k')\bigr)&:\
   \operatorname{pp}\bigl(w,k,k',\theta,L(w,k')\bigr).
\end{aligned}
\]
In all remaining cases \(\operatorname{cmp}\) is \(\top\).
Write \(\operatorname{same}(w,w')\) for
\(\exists s,r,e,q\,(\operatorname{row}(w)=(s,r,e,q)\land
\operatorname{row}(w')=(s,r,e,q))\), and similarly \(\operatorname{same}(k,k')\)
for equality of the kinds and the four coordinates of two tickets.

Next come the validity \(\operatorname{val}(j)\) of a job, the fixed test
\(F(j,o)\) and the single test \(S(j,o,i)\) of Definition~\ref{def:job}.
For the main program let \(\mathbf m=(s,r,e,a,b,y,v,x^-,x^+)\). Then
\[
\begin{aligned}
 \operatorname{val}(\cell{main}(\mathbf m))&:\
   \operatorname{inst}(s,r,e)\land x^-<_Xx^+\land
   \textstyle\bigwedge_{x\in\{a,b,y,x^-,x^+\}}\operatorname{lev}(x)=s,\\
 F\bigl(\cell{main}(\mathbf m),\cell{main}(w,z)\bigr)&:\
   \exists q\,(\operatorname{row}(w)=(s,r,e,q))\land
   x^-<_Xz\land z<_Xx^+\land\operatorname{col}(z,y,v),\\
 S\bigl(\cell{main}(\mathbf m),\cell{main}(w,z),k\bigr)&:\
   \textstyle\bigvee_\delta\exists x\,(\operatorname{tic}(k)=\delta(s,r,e,x))
   \to\exists\pi\,(L(w,k)=\pi),\\
 S\bigl(\cell{main}(\mathbf m),\cell{main}(w,z),x\bigr)&:\
   \forall q,\gamma\,\bigl[\,\operatorname{prop}(w)=q\land
     \operatorname{lev}(x)=s\land x\ne y\\
 &\qquad\qquad\land\operatorname{col}(a,x,\gamma)\land
     \operatorname{gate}\ \to\ \operatorname{col}(z,x,\gamma)\,\bigr].
\end{aligned}
\]
Here \(\operatorname{prop}(w)=q\) is
\(\exists s',r',e'\,(\operatorname{row}(w)=(s',r',e',q))\), and
\(\operatorname{gate}\) is the disjunction of
\eqref{copy:hit}, \eqref{copy:pair} and \eqref{copy:edge}:
\[
\begin{aligned}
 (s<q\land v=q)\ \lor\
 \bigl(s<q\land\operatorname{col}(b,y,v)\land
   (\operatorname{col}(x,y,q)\lor\operatorname{col}(b,x,\gamma))\bigr)\ \lor\
 \bigl(W(a,b)\land\operatorname{col}(b,x,\gamma)\bigr).
\end{aligned}
\]
For the other two programs, let \(\iota,\kappa\) be row instructions
in the first column and ticket instructions in the second.
\begin{center}
\begin{tabular}{@{}lll@{}}
\toprule
 & \(j=\cell{row}(w_0,\iota)\) & \(j=\cell{tic}(k_0,\iota)\)\\
\midrule
\(\operatorname{val}(j)\) & \(\operatorname{leg}(w_0,\iota)\) &
  \(\operatorname{leg}(k_0,\iota)\)\\
\(F(j,o)\) & \(\operatorname{same}(w_0,w)\land\operatorname{hold}(w,\iota)\)
  at \(o=\cell{row}(w)\) &
  \(\operatorname{same}(k_0,k)\land\operatorname{hold}(k,\iota)\)
  at \(o=\cell{tic}(k)\)\\
\(S(j,o,\kappa)\) & \(\operatorname{hold}(w_0,\kappa)\land
  \operatorname{cmp}(w_0;\iota,\kappa)\) &
  \(\operatorname{hold}(k_0,\kappa)\land
  \operatorname{cmp}(k_0;\iota,\kappa)\)\\
 & \(\qquad\to\operatorname{hold}(w,\kappa)\) &
  \(\qquad\to\operatorname{hold}(k,\kappa)\)\\
\bottomrule
\end{tabular}
\end{center}
In all remaining cases \(F(j,o)\) is \(\bot\) and \(S(j,o,i)\) is \(\top\).

\subsection{The network}

Write \(\site(Q)\) for the first coordinate of a profile. The role of
\(Q\) is state for \(\B\), reader for \(\Rd\), and selector for the other
three forms. The formula \(\operatorname{val}(Q)\) is
\begin{center}
\begin{tabular}{@{}ll@{\qquad}ll@{}}
\(\B(s,b)\): & \(c_0<s\land s<b\) &
\(\Rd(s,u,v)\): & \(c_0<s\land s<u\land s<v\)\\
\(\J(s,p,t)\): & \(c_0<s\land s<p\land p<t\) &
\(\G(s,j)\): & \(c_0<s\land\operatorname{val}(j)\)\\
\multicolumn{4}{@{}l}{\(\Ctl(s,p,t,d)\):\quad
  \(c_0<s\land s<p\land p<t\land\prof(d)=\B(p,t)\).}
\end{tabular}
\end{center}
For a finite list \(A\) of levels, \(\operatorname{tag}(Q,A)\) says that every tag of \(Q\)
is in \(A\). It is \(b\in A\) for \(\B(s,b)\), it is \(u\in A\land v\in A\) for
\(\Rd(s,u,v)\), \(\J(s,u,v)\) and \(\Ctl(s,u,v,d)\), and it is \(\top\) for
\(\G(s,j)\). The formula \(\operatorname{typ}(Q,Q',m)\) is given
by the following cases, and is \(\bot\) in all others.
\begin{center}
\begingroup\renewcommand{\arraystretch}{1.15}
\begin{tabular}{@{}llll@{}}
\toprule
\(Q\) & \(Q'\) & \(m\) & \(\operatorname{typ}(Q,Q',m)\)\\
\midrule
\(\B(s,b)\) & \(\Rd(s',u,v)\) & \(\cell{mark}\) & \(\top\)\\
\(\Rd(s,u,v)\) & \(\G(s',j)\) & \(\cell{input}(i)\) & \(\top\)\\
\(\Rd(s,u,v)\) & \(\J(s',p,t)\) & \(\cell{arg}(x)\) &
  \(\site(\prof(x))=p\land\operatorname{tag}(\prof(x),\{u,v\})\)\\
\(\Rd(s,u,v)\) & \(\Ctl(s',p,t,d)\) & \(\cell{both}(x,y)\) &
  \(\bigwedge_{z\in\{x,y\}}\exists u',v'\in\{u,v,t\}\,(\prof(z)=\Rd(p,u',v'))\)\\
\(\Rd(s,u,v)\) & \(\Ctl(s',p,t,d)\) & \(\cell{keep}(a)\) &
  \(\exists u',v'\in\{u,v,t\}\,(\prof(a)=\J(p,u',v'))\)\\
\(\B(s,b)\) & \(\G(s',j)\) & \(\cell{answer}(j',o)\) & \(j=j'\land F(j,o)\)\\
\(\B(s,b)\) & \(\Ctl(s',p,t,d)\) & \(\cell{control}(d',z)\) &
  \(d=d'\land\prof(z)=\B(p,t)\)\\
\(\B(s,b)\) & \(\J(s',p,t)\) & \(\cell{copy}(r_1,r_2,r_3,z)\) &
  \(\prof(r_1)=\prof(r_2)=\prof(r_3)=\prof(z)\)\\
 & & & \(\qquad\land\operatorname{fit}(\prof(r_1);p,t,b)\)\\
\bottomrule
\end{tabular}
\endgroup
\end{center}
Here \(\operatorname{fit}(Q;p,t,b)\) says that \(Q\) is one of
\(\B(p,t)\), \(\Rd(p,t,b)\), \(\J(p,t,b)\), \(\Ctl(p,t,b,d)\) for some
\(d\), or \(\G(p,j)\) for some \(j\). The exact typing of an entry is
\[
\begin{aligned}
 \operatorname{ok}(Q,Q',\blank)&:\ \site(Q)\ne\site(Q')\ \text{or the forms of }
   Q,Q'\text{ are not, in either order, }\B,\G\text{ or }\B,\Ctl,\\
 \operatorname{ok}(Q,Q',m)&:\ \site(Q)=\site(Q')\land
   \bigl(\operatorname{typ}(Q,Q',m)\lor\operatorname{typ}(Q',Q,m)\bigr)
   \qquad(m\ne\blank).
\end{aligned}
\]
The obligation \(\operatorname{ob}(m,m')\) which an entry \(m'\) of a marked
reader imposes on the entry \(m\) of the state is
\[
\begin{aligned}
 \operatorname{ob}\bigl(\cell{answer}(j,o),\cell{input}(i)\bigr)&:\ S(j,o,i),\\
 \operatorname{ob}\bigl(\cell{control}(d,z),\cell{both}(x,y)\bigr)&:\
   M(z,x)=\cell{mark}\land M(z,y)=\cell{mark},\\
 \operatorname{ob}\bigl(\cell{control}(d,z),\cell{keep}(a)\bigr)&:\
   \forall r_1,r_2,r_3\,\bigl[\exists z'\,M(z,a)=\cell{copy}(r_1,r_2,r_3,z')\\
 &\qquad\qquad\leftrightarrow
   \exists z'\,M(d,a)=\cell{copy}(r_1,r_2,r_3,z')\bigr],\\
 \operatorname{ob}\bigl(\cell{copy}(r_1,r_2,r_3,z),\cell{arg}(x)\bigr)&:\
   z\ne x\land\textstyle\bigwedge_{1\le i<j\le3}\forall m\,\bigl[M(r_i,x)=m\\
 &\qquad\qquad\land M(r_j,x)=m\to M(z,x)=m\bigr],
\end{aligned}
\]
and \(\top\) in all other cases. The test for the three entries of a
triangle is
\[
\begin{aligned}
 \operatorname{tri}(m_1,m_2,m_3):\quad
 &\bigl(m_1=\cell{mark}\to\operatorname{ob}(m_2,m_3)\land\operatorname{ob}(m_3,m_2)\bigr)\\
 \land\ &\bigl(m_2=\cell{mark}\to\operatorname{ob}(m_1,m_3)\land\operatorname{ob}(m_3,m_1)\bigr)\\
 \land\ &\bigl(m_3=\cell{mark}\to\operatorname{ob}(m_1,m_2)\land\operatorname{ob}(m_2,m_1)\bigr).
\end{aligned}
\]
For the requests let \(\operatorname{adm}(Q;x,m)\) say that \(Q\) and
\(\prof(x)\) have the same site and different roles and that
\(\operatorname{ok}(Q,\prof(x),m)\) holds. All variables in the
following axioms, apart from the records \(Q,m,m'\), are nodes.

\begin{enumerate}[label=(N\arabic*),leftmargin=2.9em]
\item \(\operatorname{val}(\prof(z))\).
\item \(M(x,y)=M(y,x)\).
\item \(\operatorname{ok}\bigl(\prof(x),\prof(y),M(x,y)\bigr)\).
\item \(\operatorname{tri}\bigl(M(x,y),M(x,z),M(y,z)\bigr)\).
\item \(\operatorname{val}(Q)\to\exists z\,(\prof(z)=Q)\).
\item \(\operatorname{val}(Q)\land\operatorname{adm}(Q;x,m)\land
  \operatorname{tri}\bigl(m,m,M(x,x)\bigr)\)\\
  \(\qquad\to\exists z\,\bigl(\prof(z)=Q\land M(z,x)=m\bigr)\).
\item \(\operatorname{val}(Q)\land x\ne y\land\operatorname{adm}(Q;x,m)\land
  \operatorname{adm}(Q;y,m')\)\\
  \(\qquad\land\operatorname{tri}\bigl(m,m,M(x,x)\bigr)
  \land\operatorname{tri}\bigl(m,m',M(x,y)\bigr)\)\\
  \(\qquad\land\operatorname{tri}\bigl(m',m,M(y,x)\bigr)
  \land\operatorname{tri}\bigl(m',m',M(y,y)\bigr)\)\\
  \(\qquad\to\exists z\,\bigl(\prof(z)=Q\land M(z,x)=m\land M(z,y)=m'\bigr)\).
\end{enumerate}
Axioms (N5)--(N7) are the small witness axiom (Axiom~\ref{ax:small}) for
zero, one and two arguments. The sentence \(\Phi\) is the
conjunction of (S1)--(S7), (G1)--(G9) and (N1)--(N7).

%% file: references.tex
% Bibliographic data for [Ben74]-[Woo78] were taken from the reference
% list of [PT]; [P80] and [P97] were checked against scans (see
% parallel/R379_History.txt). Entries marked VERIFY need checking
% against the original before submission.